\documentclass[12pt,a4paper]{article}

\usepackage{iftex}
\ifPDFTeX
  \usepackage[T1]{fontenc}
\fi
\usepackage[a4paper,textwidth=156mm,textheight=242mm,heightrounded,centering,footskip=28pt]{geometry}
\usepackage{amsmath,amssymb,amsthm,amsfonts,mathtools}
\IfFileExists{newtxtext.sty}
  {\usepackage{newtxtext,newtxmath}}
  {\usepackage[T1]{fontenc}\usepackage{mathptmx}}
\usepackage{microtype}
\usepackage{mathrsfs}
\DeclareFontFamily{U}{rsfs}{\skewchar\font127}
\DeclareFontShape{U}{rsfs}{m}{n}{<-6.5>rsfs5<6.5-8>rsfs7<8->rsfs10}{}
\usepackage{enumitem}
\setlist[enumerate]{topsep=4pt,itemsep=3pt,parsep=0pt}
\usepackage{cite}
\usepackage{aliascnt}
\usepackage{xurl}
\usepackage[colorlinks=true,linkcolor=blue,citecolor=red,urlcolor=black]{hyperref}
\usepackage[nameinlink,capitalise,noabbrev]{cleveref}

\numberwithin{equation}{section}
\allowdisplaybreaks[3]
\newtheorem{theorem}{Theorem}[section]
\newaliascnt{proposition}{theorem}
\newtheorem{proposition}[proposition]{Proposition}
\aliascntresetthe{proposition}
\newaliascnt{lemma}{theorem}
\newtheorem{lemma}[lemma]{Lemma}
\aliascntresetthe{lemma}
\newaliascnt{corollary}{theorem}
\newtheorem{corollary}[corollary]{Corollary}
\aliascntresetthe{corollary}
\theoremstyle{definition}
\newaliascnt{definition}{theorem}

\aliascntresetthe{definition}
\newaliascnt{example}{theorem}
\newtheorem{example}[example]{Example}
\aliascntresetthe{example}
\theoremstyle{remark}
\newaliascnt{remark}{theorem}
\newtheorem{remark}[remark]{Remark}
\aliascntresetthe{remark}

\title{Integral Rigidity of Tensor Products of Regular Matroids}
\author{Houshan Fu \and Yujiao Ma \and Suijie Wang}
\date{}
\hypersetup{
  pdftitle={Integral Rigidity of Tensor Products of Regular Matroids},
  pdfauthor={Houshan Fu; Yujiao Ma; Suijie Wang}
}

\begin{document}
\maketitle

\begin{abstract}
Consider two Kronecker products, each with two full-row-rank totally unimodular factors. We prove that every isomorphism between the rational vector matroids of the two products lifts to unimodular row operations and column sign changes, even if it does not preserve the fibres.
The induced isomorphisms between the quotients by the integer spans of corresponding column subsets commute with the natural quotient maps.
For each prime $p$, the subgroup of a quotient annihilated by $p$ determines the rank drop of the corresponding column submatrix modulo $p$.
Over any field, every full-row-rank representation of the rational product is projectively equivalent to the image of the Kronecker product matrix in that field. Thus the rational product is representable in characteristic $p$ exactly when reduction modulo $p$ preserves the rank of every column subset. Testing $p=2$ suffices to decide regularity.
We compute the quotients recursively along a Seymour decomposition of one factor, using the images of the separator columns at $2$- and $3$-sums.
For cycle matroids of connected simple graphs, the quotients are the first integral homology groups of square complexes on complete bipartite graphs.
For all integers $d\ge1$ and $n\ge d+2$, we give an explicit rational basis of the tensor square of the cycle matroid of $K_n$ such that the associated quotient is cyclic of order $d$.

\medskip


\medskip

\end{abstract}

\section{Introduction}

Two full-row-rank integer matrices can define the same rational vector matroid while having nonisomorphic quotients by the integer spans of corresponding column subsets. For~instance,~in
\[
 A=\begin{bmatrix}1&0&1\\0&1&1\end{bmatrix},
 \qquad
 B=\begin{bmatrix}1&0&1\\0&1&2\end{bmatrix},
\]
every pair of columns is linearly independent over $\mathbb Q$, yet the quotient of $\mathbb Z^2$ by the integer span of columns $1$ and $3$ is trivial for $A$ and cyclic of order $2$ for $B$.
The quotients do agree for full-row-rank totally unimodular representations of a regular matroid. On a fixed ground set, such representations differ only by unimodular row operations and column sign changes (see \cite{BackmanBakerYuen} and the discussion after \cref{lem:unit-basis-equivalence}).
A Kronecker product of two such matrices need not be totally unimodular, and its rational vector matroid need not be regular \cite{FuMaWang}.
Does every isomorphism between the rational vector matroids of such products still lift to an integral equivalence, even when it does not respect the product labels?

All matroids considered here are finite, and we follow Oxley \cite{Oxley} for standard matroid terminology.
For a matroid $M$, we write $E(M)$ for its ground set, $r_M$ for its rank function, $r(M)=r_M(E(M))$ for its rank, and $\mathcal B(M)$ for its family of bases.
For a matrix $A$ over a field $\mathbb F$, we denote its vector matroid by $M_{\mathbb F}[A]$, or simply $M[A]$ when the ambient field is clear from context.
Columns of a representation are labelled by the ground set of the matroid.
Whenever we fix a matroid isomorphism, we identify corresponding column labels and interpret equalities of vector matroids under this identification.
For a column-labelled matrix $A$, we write $A_e$ for column $e$ and $A_X$ for the submatrix on a column subset $X$.
By convention, empty products and determinants of $0\times0$ matrices equal $1$.

Recall that an integer matrix $A$ is \emph{totally unimodular}, abbreviated \textup{TU}, if every square submatrix $A'$ satisfies $\det A'\in\{0,\pm1\}$.
For each prime $p$, write $\mathbb F_p$ for the prime field of order $p$. A matroid is \emph{binary} if it is representable over $\mathbb F_2$.
A matroid $M$ is \emph{regular} if it is representable over every field.
By \cite[Theorem~6.6.3]{Oxley}, regularity holds if and only if $M=M_{\mathbb Q}[A]$ for some \textup{TU} integer matrix $A$, and if and only if $M$ is binary and representable over some field of characteristic different from $2$.
A square integer matrix is \emph{unimodular} if its determinant is $\pm1$, and a \emph{diagonal sign matrix} is a square diagonal matrix with diagonal entries in $\{\pm1\}$.

Let $A$ be a full-row-rank integer matrix with $r$ rows, and write $\mathcal B(A):=\mathcal B(M_{\mathbb Q}[A])$.
Following the standard definition of the multiplicity function of a representable arithmetic matroid \cite[Definition~2.4]{PagariaPaolini}, for each subset $X$ of column labels we write
\[
 \Gamma_A(X):=\mathbb Z^r/\langle A_e:e\in X\rangle_{\mathbb Z},
 \qquad
 m_A(X):=|\operatorname{Tor}\Gamma_A(X)|,
\]
where $\operatorname{Tor}$ denotes the torsion subgroup. Thus, $m_A$ is the multiplicity function of the arithmetic matroid represented by the columns of $A$.
These quotients form the realizable matroid over $\mathbb Z$ associated with the columns of $A$ in the sense of Fink and Moci \cite[Section~2]{FinkMoci}. Their torsion orders are the corresponding multiplicities of the realized arithmetic matroid \cite{DAdderioMoci}.
Whenever $X\in\mathcal B(A)$, the quotient $\Gamma_A(X)$ is finite and $m_A(X)=|\det A_X|=|\Gamma_A(X)|$.
Now let $M$ and $N$ be regular matroids with full-row-rank \textup{TU} integer representations $A$ and $B$, respectively.
Set $E:=E(M)\times E(N)$ and label the column $A_e\otimes B_f$ of the Kronecker product $A\otimes B$ by $(e,f)\in E$.
For $e\in E(M)$ and $f\in E(N)$, we call $\{e\}\times E(N)$ an \emph{$N$-fibre} and $E(M)\times\{f\}$ an \emph{$M$-fibre}.
Viewing entries of $A\otimes B$ in a field $\mathbb F$ via the canonical ring homomorphism $\mathbb Z\to\mathbb F$ gives the \emph{represented tensor product} $M_{\mathbb F}[A\otimes B]$.
For $X\subseteq E$, we write
\[
 \Gamma_{M,N}(X):=\Gamma_{A\otimes B}(X),
 \qquad
 m_{M,N}(X):=m_{A\otimes B}(X).
\]
Whenever $X\subseteq Y\subseteq E$, the inclusion of integer column spans induces a natural surjective quotient homomorphism $\Gamma_{M,N}(X)\to\Gamma_{M,N}(Y)$.
As verified in \cref{sec:integral-data}, these groups and quotient maps depend only on $M$ and $N$ up to compatible isomorphism.

The tensor products introduced by Las Vergnas \cite{LasVergnas} are defined in terms of matroid ranks. In the represented setting, Fu, Ma, and Wang \cite[Proposition~2.1]{FuMaWang} showed that, over a fixed field, the product of two binary matroids is independent of the representations of the two factors.
There can be other abstract tensor products: even a generic linear tensor product need not be maximal among them \cite{Tyomkyn,TyomkynGeneric}. For further work on product constructions and their applications, see \cite{Anderson,BercziEtAlSTOC,BercziEtAlSODA,BrakensiekEtAl}.
We compare represented products of regular matroids, allowing the two pairs of factors to differ. The lifting theorem applies to an arbitrary isomorphism of the rational products, with no requirement that it map fibres to fibres.
The representation-uniqueness part of this conclusion is related to existing results on arithmetic matroids. For the tensor products considered here, the associated arithmetic matroids are torsion-free and surjective, and hence satisfy the strong gcd property \cite[Corollary~3.6]{PagariaPaolini}. Consequently, their underlying rational matroids and basis multiplicities determine their full multiplicity functions; Pagaria's uniqueness theorem \cite[Theorem~3.10]{PagariaToric} then gives uniqueness of the essential integral representation. These results do not, however, show that an isomorphism of rational tensor-product matroids forces the corresponding basis multiplicities to agree. Establishing this equality is the new step in our argument, and we obtain it through a Gram determinant comparison.

Independently of the integral lifting result, we prove a field-level representation-rigidity result for these tensor products. The classical unique-representation theorem for regular matroids implies that two representations of either factor over the same field are projectively equivalent. However, this does not by itself imply the corresponding statement for their Kronecker product, which need not be regular. The additional point is to recover the tensor structure from an arbitrary representation of the product: we first normalize the representations on a family of complementary fibres, and then use fundamental circuits in the other factor to force the columns outside these fibres to have the corresponding tensor form. If that factor is disconnected, we carry out the argument separately on each of its connected components. We thereby obtain projective uniqueness for every full-row-rank representation of the rational tensor-product matroid over every field; see \cref{prop:tensor-representation-rigidity}. This proposition is also essential for the characteristic analysis below: it allows us to turn rank drops of the displayed matrix into a criterion for representability of the rational matroid itself.

\begin{theorem}\label{thm:integral-rigidity}
Let $A,B,A',B'$ be full-row-rank \textup{TU} integer representations of regular matroids $M,N,M',N'$, respectively, such that
\[
 M_{\mathbb Q}[A\otimes B]\cong M_{\mathbb Q}[A'\otimes B'].
\]
Fix such an isomorphism and use a common order on the identified column label set $E$.
Then there exist a unimodular matrix $P$ and a diagonal sign matrix $D$ with the following properties:
\begin{enumerate}[label=\textnormal{(\roman*)},leftmargin=2.5em]
\item The Kronecker product matrices satisfy
\[
 A'\otimes B'=P(A\otimes B)D.
\]
\item Over every field $\mathbb F$, the chosen column identification is an isomorphism
\[
 M_{\mathbb F}[A\otimes B]\cong M_{\mathbb F}[A'\otimes B'].
\]
\item For every $X\subseteq E$, multiplication by $P$ induces a group isomorphism
\[
 \Gamma_{M,N}(X)\longrightarrow \Gamma_{M',N'}(X),
 \qquad [\mathbf v]\longmapsto[P\mathbf v],
\]
and these isomorphisms commute with the natural quotient maps for nested subsets.
\end{enumerate}
\end{theorem}

Conversely, let $T\in\mathbb Z^{r\times E}$ and $S\in\mathbb Z^{r'\times E}$ be full-row-rank integer matrices.
Any family of isomorphisms $\varphi_X:\Gamma_T(X)\xrightarrow{\sim}\Gamma_S(X)$ for $X\subseteq E$ commuting with the natural quotient maps arises from an integral equivalence $S=PTD$.
The argument uses Fink and Moci's recovery of column generators from the kernels of the quotient maps for singletons \cite[p.~689]{FinkMoci}.
Indeed, at $X=\varnothing$ the isomorphism $\varphi_\varnothing:\mathbb Z^r\xrightarrow{\sim}\mathbb Z^{r'}$ forces $r=r'$ and is given by a unimodular matrix $P\in\operatorname{GL}_r(\mathbb Z)$.
For each $x\in E$, commutativity for $\varnothing\subseteq\{x\}$ shows that $P$ maps the kernel $\langle T_x\rangle_{\mathbb Z}$ onto $\langle S_x\rangle_{\mathbb Z}$.
A nonzero cyclic subgroup $\langle S_x\rangle_{\mathbb Z}\subseteq\mathbb Z^r$ has exactly two generators, $\pm S_x$. If the subgroup is zero, both columns are zero. Hence $PT_x=\pm S_x$ for every $x\in E$.
Surjectivity of $\mathbb Z^r\to\Gamma_T(X)$ then implies $\varphi_X([\mathbf v])=[P\mathbf v]$ for every $X\subseteq E$.
In \cref{ex:non-cartesian}, we give pairs of regular factors whose rational products are isomorphic although no isomorphism takes fibres to fibres, even if the two factors may be interchanged.

The integral lift preserves a given isomorphism over every field. For a fixed pair of factors, however, the vector matroid $M_{\mathbb F}[A\otimes B]$ can vary with the characteristic \cite{BercziEtAlSODA,FuMaWang}.
We define the set of \emph{exceptional primes} of $(M,N)$ by
\[
 \mathcal E(M,N):=
 \bigl\{p\text{ prime}:M_{\mathbb F_p}[A\otimes B]\ne M_{\mathbb Q}[A\otimes B]\bigr\},
\]
which is independent of the chosen \textup{TU} representations $A$ and $B$ by \cref{thm:integral-rigidity}\textup{(ii)}.
A rank drop modulo $p$ only rules out the reduction of the given matrix. To rule out other representations in characteristic $p$, we prove in \cref{prop:tensor-representation-rigidity} that any full-row-rank representation of the rational product over a field is projectively equivalent to the image of $A\otimes B$ in that field.
Smith normal form then expresses the rank drop of $(A\otimes B)_X$ as $\dim_{\mathbb F_p}\Gamma_{M,N}(X)[p]$. Therefore the exceptional primes are exactly the prime divisors of rational basis multiplicities, as stated in \cref{thm:regular-characteristic-ranks}.
For general matroids, any finite set of primes can occur as the exact set of excluded characteristics of a matroid representable in characteristic $0$ \cite[Proposition~6.8.7]{Oxley}. Here a characteristic is excluded if the matroid has no representation over any field of that characteristic.
By B\'erczi et al.\ \cite[expanded version, Lemma~5.9]{BercziEtAlSODA}, for every prime $p$ and every $k\ge p+1$, the matroid represented over $\mathbb Q$ by
\[
 \begin{pmatrix}
  1&0&1\\
  0&1&1
 \end{pmatrix}^{\otimes k}
\]
has excluded characteristic $p$.
For two regular matroids $M$ and $N$, \cref{cor:even-basis-regularity} shows that every nonempty set $\mathcal E(M,N)$ contains $2$. Thus their rational tensor product is regular precisely when $2$ is not exceptional.
For simple regular factors on nonempty ground sets, the regularity criterion of Fu, Ma, and Wang \cite[Main Theorem~(i)]{FuMaWang} determines precisely when $\mathcal E(M,N)=\varnothing$.

To compute $\Gamma_{M,N}(X)$ along a Seymour decomposition of $M$, we keep the images of the tensor columns in the quotient associated with each node of the decomposition. At a $1$-sum, we take the direct sum of the quotients. At a $2$- or $3$-sum, we glue the two quotients along a common free abelian boundary group. The quotient presentation in \cref{thm:integral-gluing}(i) is an instance of the standard pushout construction for modules; the general pushout framework for matroids over a ring is discussed by Fink and Moci \cite[Section~2]{FinkMoci}. Our contribution is to identify the boundary group and boundary maps explicitly for the tensor-product representations arising from Seymour decompositions, and to prove the compatibility needed for recursive computation. This gives the recursion in \cref{cor:seymour-recursion}. It also leads to the inheritance of exceptional primes across $1$- and $2$-sums in \cref{cor:gluing-exceptional-monotone}.

A rational basis can have odd multiplicity greater than $1$ even when $2$ is exceptional for the product. For instance, \cref{prop:complete-graph-multiplicities} gives bases of multiplicities $2$ and $3$ in the tensor square of the cycle matroid of $K_5$.
For a graph $G$, write $M(G)$ for its cycle matroid.
Set $\mathcal K_n:=M(K_n)$ for the complete graph $K_n$, and let $A_{K_n}\in\mathbb Z^{(n-1)\times\binom{n}{2}}$ be a full-row-rank \textup{TU} representation of $\mathcal K_n$.

\begin{theorem}\label{thm:intro-realizations}
For every integer $d\ge1$, there exists a basis $X$ of $M_{\mathbb Q}[A_{K_{d+2}}\otimes A_{K_{d+2}}]$ such that
\[
 m_{\mathcal K_{d+2},\mathcal K_{d+2}}(X)=d,
 \qquad
 \Gamma_{\mathcal K_{d+2},\mathcal K_{d+2}}(X)\cong\mathbb Z/d\mathbb Z.
\]
In particular, $p\in\mathcal E(\mathcal K_{p+2},\mathcal K_{p+2})$ for every prime $p$.
\end{theorem}

The conclusion concerning excluded characteristics is related to the result of B\'erczi et al.\ cited above, but the constructions are different. Their result concerns iterated tensor powers of $U_{2,3}$, whereas our construction uses the tensor square of the cycle matroid of a complete graph. More importantly, our theorem realizes every positive integer $d$ as a basis multiplicity and identifies the corresponding quotient group as $\mathbb Z/d\mathbb Z$. Thus, the assertion that every prime can occur as an exceptional characteristic is a consequence of a more precise integral realization result.

Babson and Billera \cite[Section~5, Example~5.3]{BabsonBillera} also constructed examples with arbitrarily large integer parameters, using square complexes whose $1$-skeleton is $K_{3,2d}$. In the integral cycle-lattice coordinates used here, their normal yields a basis quotient isomorphic to $\mathbb Z/d\mathbb Z$ for the rectangular product $M(K_3)\otimes M(K_{2d})$. Our construction instead treats the symmetric tensor square $M(K_n)\otimes M(K_n)$ and gives the bound $n\ge d+2$.

Let $G$ and $H$ be connected simple graphs on disjoint vertex sets. Each pair consisting of an edge of $G$ and an edge of $H$ determines a four-cycle in the complete bipartite graph with parts $V(G)$ and $V(H)$. For $X\subseteq E(G)\times E(H)$, attach a square along each four-cycle labelled by $X$ to form the CW complex $\mathscr S_X(G,H)$.
The complete-graph case uses the square model of Babson and Billera \cite[Section~5]{BabsonBillera}. In \cref{thm:graphic-homology}, the incidence representations of the two factors induce the isomorphisms
\[
 \Gamma_{M(G),M(H)}(X)\cong H_1(\mathscr S_X(G,H);\mathbb Z),
\]
and these isomorphisms are compatible with the natural quotient maps and the maps induced by inclusions as $X$ grows. When both graphs have at least two vertices, the rational bases correspond to the cellular spanning $2$-trees of the full square complex \cite{DuvalKlivansMartin}.

\section{Integral rigidity of tensor products}\label{sec:integral-rigidity}

The fibres first let us recover a representation up to projective equivalence. To compare integer representations after a relabelling, we use the Gram determinant, which is unchanged by column permutations. Each tensor matrix minimizes this determinant among the integer matrices in its rational projective equivalence class. Therefore two such matrices in the same class attain the same minimum. The equality case fixes the absolute values of the maximal minors, and normalization at a common unit basis gives the integral lift.

Throughout, for every positive integer $n$, write $[n]:=\{1,\ldots,n\}$, with $[0]:=\varnothing$.
We fix linear orders on the row and column label sets of each matrix and write $A_{Y,X}$ for the submatrix on rows $Y$ and columns $X$, and $A_X$ when all rows are retained.
We denote the $k\times k$ identity matrix by $\mathrm{Id}_k$, the standard basis vector with label $i$ by $\mathbf e_i$, and the transpose of $A$ by $A^{\mathsf t}$.
For a full-row-rank \textup{TU} matrix $A\in\mathbb Z^{r\times E}$ and an ordered basis $I\in\mathcal B(A)$, we have $A_I\in\operatorname{GL}_r(\mathbb Z)$.
Pivoting on $I$ yields a \textup{TU} matrix $\widetilde A:=A_I^{-1}A$ with rows labelled by $I$ and $\widetilde A_I=\mathrm{Id}_r$ \cite[Lemmas~2.2.20 and~2.2.21]{Oxley}.

\subsection{Projective uniqueness}

Two full-row-rank matrices $R$ and $R'$ over a field $\mathbb F$ with the same column label set are \emph{projectively equivalent} if $R'=PRD$ for an invertible matrix $P$ and an invertible diagonal matrix $D$ over $\mathbb F$.
By the unique-representation theorem of Brylawski and Lucas \cite{BrylawskiLucas}, any two full-row-rank representations of a regular matroid over a fixed field are projectively equivalent \cite[Proposition~6.6.5]{Oxley}.
Fibres labelled by nonloops carry representations of the opposite factor. We use these restrictions to normalize a family of complementary fibres. The fundamental circuits then constrain the columns outside this family.

\begin{proposition}\label{prop:tensor-representation-rigidity}
Let $A\in\mathbb Z^{r_A\times a}$ and $B\in\mathbb Z^{r_B\times b}$ be full-row-rank \textup{TU} matrices.
For every field $\mathbb F$, any full-row-rank $\mathbb F$-representation of $M_{\mathbb Q}[A\otimes B]$ is projectively equivalent to the entrywise image of $A\otimes B$ in $\mathbb F$.
Consequently, $M_{\mathbb Q}[A\otimes B]$ is representable over $\mathbb F$ if and only if
\[
 M_{\mathbb F}[A\otimes B]=M_{\mathbb Q}[A\otimes B].
\]
\end{proposition}

\begin{proof}
Write $M=M_{\mathbb Q}[A]$ and $N=M_{\mathbb Q}[B]$, and let $C$ be a full-row-rank $\mathbb F$-representation of $M_{\mathbb Q}[A\otimes B]$ with columns $\mathbf c_{(e,f)}$.
If $r_Ar_B=0$, both matrices have zero rows and the assertion holds. Assume $r_A,r_B>0$. We may delete the loops of $M$ and $N$, since the associated tensor columns are zero in both $A\otimes B$ and $C$.
Choose an ordered basis $I\in\mathcal B(M)$ and, for each connected component $N_\nu$ of $N$, an ordered basis $J_\nu\in\mathcal B(N_\nu)$. Put $J=\bigsqcup_\nu J_\nu$.
Left multiplication by the unimodular matrix $A_I^{-1}\otimes B_J^{-1}$ preserves $M_{\mathbb Q}[A\otimes B]$ and projective equivalence over $\mathbb F$.
By \cite[Lemmas~2.2.20 and~2.2.21]{Oxley}, we may therefore assume that $A_I=\mathrm{Id}_{r_A}$ and $B_J=\mathrm{Id}_{r_B}$, with $B$ block-diagonal across the components of $N$.

The columns indexed by $I\times J_\nu$ form a basis of the block indexed by $E(M)\times E(N_\nu)$ in $A\otimes B$. The same is true in $C$, because the two matrices represent the same labelled matroid. These bases together form the basis $I\times J$; hence the spans of the different blocks in $C$ form a direct sum. Moreover, every column indexed by $E(M)\times E(N_\nu)$ lies in the span of the corresponding block basis $I\times J_\nu$. Thus $C$ decomposes into full-row-rank representations of the restrictions to these blocks. Consequently, it suffices to prove the assertion separately for each connected component of $N$. Fix a connected component $N_\nu$. Restrict the second factor to $N_\nu$ and the representation $C$ to the corresponding block indexed by $E(M)\times E(N_\nu)$. For notational simplicity, throughout the following argument denote this component, its chosen basis, and the corresponding block matrices by $N$, $J$, $B$, and $C$, respectively. Thus, in this part of the proof, $N$ is connected. In $A\otimes B$ over $\mathbb Q$, every $N$-fibre represents $N$ and every $M$-fibre represents $M$, since the fixed factor column in each fibre is nonzero. These restrictions are the same in $C$ over $\mathbb F$. Moreover, $B$ represents $N$ over $\mathbb F$ by total unimodularity.
For each $i\in I$, the columns of $C$ on $\{i\}\times J$ form a basis of the $N$-fibre at $i$. Their union is a basis of $C$, so the fibre spans for $i\in I$ are complementary. Projective uniqueness for $N$ now lets us choose coordinates on these subspaces and scale their columns so that $\mathbf c_{(i,f)}=\mathbf e_i\otimes B_f$ for all $i\in I$ and $f\in E(N)$.
Since $I\times\{f\}$ spans the $M$-fibre at $f$, each column has the form $\mathbf c_{(e,f)}=\mathbf u_{(e,f)}\otimes B_f$ for some nonzero vector $\mathbf u_{(e,f)}\in\mathbb F^I$.

Fix $e\in E(M)$. For any $f\in E(N)\setminus J$, expand
\[
 \mathbf c_{(e,f)}=\sum_{j\in J}\gamma_j\mathbf c_{(e,j)}
\]
in the $N$-fibre at $e$.
Since $B_J=\mathrm{Id}_{r_B}$ and both this $N$-fibre and $B$ represent $N$, the fundamental circuit of $f$ with respect to $J$ has the same support in both, so $\gamma_j\ne0$ if and only if $B_{jf}\ne0$.
Comparing the $I\times\{j\}$ coordinates gives $B_{jf}\mathbf u_{(e,f)}=\gamma_j\mathbf u_{(e,j)}$.
Hence $\mathbf u_{(e,f)}$ and $\mathbf u_{(e,j)}$ are collinear whenever $j$ and $f$ are adjacent in the fundamental graph of $N$ with respect to $J$.
This fundamental graph is connected because $N$ is connected \cite[Proposition~4.3.2]{Oxley}. Thus, for each $e\in E(M)$, all vectors $\mathbf u_{(e,f)}$ with $f\in E(N)$ lie on one line; choose a nonzero vector $\mathbf u_e$ on this line.
For $e\in I$, our normalization gives $\mathbf u_e=\mathbf e_e$.
After rescaling the columns separately for each pair $(e,f)$, we may therefore assume
\[
 \mathbf c_{(e,f)}=\mathbf u_e\otimes B_f
 \qquad(e\in E(M),\ f\in E(N)).
\]
Let $U$ be the matrix with columns $\mathbf u_e$, indexed by $e\in E(M)$. Fixing any $f\in E(N)$ shows that the corresponding $M$-fibre in $C$ is represented by $U$, so $M_{\mathbb F}[U]=M$.
By the uniqueness of representations of regular matroids over a fixed field \cite[Proposition~6.6.5]{Oxley}, there are an invertible matrix $P$ and an invertible diagonal matrix $D$ such that $U=PAD$.
It follows that
\[
 C=(P\otimes\mathrm{Id}_{r_B})(A\otimes B)(D\otimes\mathrm{Id}_{|E(N)|})
\]
up to the column scalings already made. Hence $C$ is projectively equivalent to $A\otimes B$ in the connected case.

Applying this argument to each component $N_\nu$ gives projective equivalences on the corresponding blocks. Taking the direct sums of their row transformations and combining their diagonal column scalings proves that the original matrix $C$ is projectively equivalent to $A\otimes B$.
Therefore, if $M_{\mathbb Q}[A\otimes B]$ has an $\mathbb F$-representation, the image of $A\otimes B$ in $\mathbb F$ is such a representation. The reverse implication follows by taking that image itself.
\end{proof}

\subsection{Gram determinant minimization}

For any bases $I$ of $A$ and $J$ of $B$, the Kronecker submatrix $(A\otimes B)_{I\times J}=A_I\otimes B_J$ has determinant $\pm1$. Each corresponding minor of a projectively equivalent integer matrix is a nonzero integer, so its absolute value is at least $1$.
Cauchy--Binet expresses the Gram determinant as a sum over all rational bases. To transfer the bound from Cartesian bases to this sum, we compare the frequency of each column among Cartesian bases with its weighted frequency among all rational bases.

Recall that for $S,W\in\mathbb R^{r\times n}$, the Cauchy--Binet formula \cite[Section~0.8.7]{HornJohnsonMatrix} states that
\begin{equation}\label{eq:cauchy-binet}
 \det(SW^{\mathsf t})
 =\sum_{X\subseteq[n],\,|X|=r}\det(S_X)\det(W_X).
\end{equation}
Taking $W=SD$ for a diagonal matrix $D=\operatorname{diag}(d_1,\ldots,d_n)$ gives the weighted expansion
\begin{equation}\label{eq:weighted-cauchy-binet}
 \det(SDS^{\mathsf t})
 =\sum_{X\subseteq[n],\,|X|=r}(\det S_X)^2\prod_{x\in X}d_x.
\end{equation}
For an invertible matrix $P$ and column vectors $\mathbf u,\mathbf v$, the rank-one determinant identity \cite[Equation~(0.8.5.11)]{HornJohnsonMatrix} states that
\begin{equation}\label{eq:rank-one-det-lemma}
 \det(P+\mathbf u\mathbf v^{\mathsf t})
 =\det(P)\bigl(1+\mathbf v^{\mathsf t} P^{-1}\mathbf u\bigr).
\end{equation}

\begin{lemma}\label{lem:tensor-gram-identities}
Let $A\in\mathbb Z^{r_A\times a}$ and $B\in\mathbb Z^{r_B\times b}$ be full-row-rank \textup{TU} matrices with $r_A,r_B>0$.
Set $T=A\otimes B$, $\alpha=|\mathcal B(A)|$, and $\beta=|\mathcal B(B)|$.
Write $\alpha_e$ and $\beta_f$ for the numbers of bases of $A$ containing $e\in[a]$ and of $B$ containing $f\in[b]$, respectively.
Then
\begin{equation}\label{eq:regular-tensor-square-sum}
 \sum_{X\in\mathcal B(T)}m_T(X)^2
 =\det(TT^{\mathsf t})=\alpha^{r_B}\beta^{r_A},
\end{equation}
and for all $e\in[a]$ and $f\in[b]$,
\begin{equation}\label{eq:tensor-basis-incidence}
 \sum_{X\in\mathcal B(T),\,(e,f)\in X}m_T(X)^2
 =\alpha^{r_B-1}\beta^{r_A-1}\alpha_e\beta_f.
\end{equation}
\end{lemma}

\begin{proof}
By \eqref{eq:cauchy-binet} and total unimodularity, each basis of $A$ or $B$ contributes $1$ to its Gram determinant and each nonbasis contributes $0$, so $\det(AA^{\mathsf t})=\alpha>0$ and $\det(BB^{\mathsf t})=\beta>0$.
By the mixed-product property $TT^{\mathsf t}=(AA^{\mathsf t})\otimes(BB^{\mathsf t})$ \cite[Lemma~4.2.10]{HornJohnsonTopics} and the Kronecker determinant formula \cite[Section~4.2, Problem~1]{HornJohnsonTopics},
\[
 \det(TT^{\mathsf t})
 =\det(AA^{\mathsf t})^{r_B}\det(BB^{\mathsf t})^{r_A}
 =\alpha^{r_B}\beta^{r_A}>0.
\]
In particular, $T$ has full row rank, and expanding $\det(TT^{\mathsf t})$ via \eqref{eq:cauchy-binet} yields
\[
 \det(TT^{\mathsf t})
 =\sum_{X\subseteq[a]\times[b],\,|X|=r_Ar_B}(\det T_X)^2
 =\sum_{X\in\mathcal B(T)}m_T(X)^2,
\]
proving \eqref{eq:regular-tensor-square-sum}.

Next, let $R$ be any full-row-rank integer matrix of positive rank.
Assign weight $1+z$ to column $j$ and weight $1$ to all other columns, so that $\prod_{x\in X}d_x$ equals $1+z$ when $j\in X$ and $1$ otherwise.
Viewing this diagonal weighting as the rank-one update $RR^{\mathsf t}+zR_jR_j^{\mathsf t}$ and comparing \eqref{eq:weighted-cauchy-binet} with \eqref{eq:rank-one-det-lemma} gives
\[
 \det(RR^{\mathsf t})+z\sum_{X\in\mathcal B(R),\,j\in X}m_R(X)^2
 =\det(RR^{\mathsf t}+zR_jR_j^{\mathsf t})
 =\det(RR^{\mathsf t})\bigl(1+zR_j^{\mathsf t}(RR^{\mathsf t})^{-1}R_j\bigr).
\]
Equating the coefficients of $z$ yields
\begin{equation}\label{eq:tensor-incidence-coefficient}
 \sum_{X\in\mathcal B(R),\,j\in X}m_R(X)^2
 =\det(RR^{\mathsf t})\,R_j^{\mathsf t}(RR^{\mathsf t})^{-1}R_j.
\end{equation}
Applying \eqref{eq:tensor-incidence-coefficient} to $R=A$ and $R=B$, where every basis has multiplicity $1$, gives
\[
 A_e^{\mathsf t}(AA^{\mathsf t})^{-1}A_e=\frac{\alpha_e}{\alpha},
 \qquad
 B_f^{\mathsf t}(BB^{\mathsf t})^{-1}B_f=\frac{\beta_f}{\beta}.
\]
Since $(TT^{\mathsf t})^{-1}=(AA^{\mathsf t})^{-1}\otimes(BB^{\mathsf t})^{-1}$ and $T_{(e,f)}=A_e\otimes B_f$, the quadratic form for $R=T$ at $j=(e,f)$ factors as
\[
 T_{(e,f)}^{\mathsf t}(TT^{\mathsf t})^{-1}T_{(e,f)}
 =\bigl(A_e^{\mathsf t}(AA^{\mathsf t})^{-1}A_e\bigr)
  \bigl(B_f^{\mathsf t}(BB^{\mathsf t})^{-1}B_f\bigr)
 =\frac{\alpha_e\beta_f}{\alpha\beta}.
\]
Substituting this identity together with \eqref{eq:regular-tensor-square-sum} into \eqref{eq:tensor-incidence-coefficient} proves \eqref{eq:tensor-basis-incidence}.
\end{proof}

\begin{lemma}\label{lem:unit-basis-equivalence}
Let $T,S\in\mathbb Z^{r\times n}$, with $r>0$, be full-row-rank matrices that are projectively equivalent over $\mathbb Q$.
Suppose that
\[
 |\det S_X|=|\det T_X|
 \qquad(X\subseteq[n],\ |X|=r)
\]
and $|\det T_{X_0}|=1$ for some $X_0\subseteq[n]$ of size $r$.
Then $S=QTD_\varepsilon$ for some $Q\in\operatorname{GL}_r(\mathbb Z)$ and some diagonal sign matrix $D_\varepsilon$.
\end{lemma}

\begin{proof}
Write $S=PTD$, where $P\in\operatorname{GL}_r(\mathbb Q)$ and $D=\operatorname{diag}(d_1,\ldots,d_n)$ has nonzero rational entries.
Since $|\det S_{X_0}|=|\det T_{X_0}|=1$, both $T_{X_0}$ and $S_{X_0}$ belong to $\operatorname{GL}_r(\mathbb Z)$, and we may set
\[
 W:=T_{X_0}^{-1}T,
 \qquad
 W':=S_{X_0}^{-1}S,
\]
with rows labelled by $X_0$.
Using $S_{X_0}=PT_{X_0}D_{X_0,X_0}$, the left factor $P$ cancels to give $W'=D_{X_0,X_0}^{-1}WD$.
For $i\in X_0$ and $j\notin X_0$, Cramer's rule expresses $W_{ij}$ as $\det T_{(X_0\setminus\{i\})\cup\{j\}}/\det T_{X_0}$ up to a sign depending on the column order.
Because $|\det T_{X_0}|=|\det S_{X_0}|=1$, we obtain $|W'_{ij}|=|\det S_{(X_0\setminus\{i\})\cup\{j\}}|=|\det T_{(X_0\setminus\{i\})\cup\{j\}}|=|W_{ij}|$.
Since $W_{X_0}=W'_{X_0}=\mathrm{Id}_r$, the equality $|W'_{ij}|=|W_{ij}|$ holds for all $i\in X_0$ and $j\in[n]$.
In the entrywise relation $W'_{ij}=(d_j/d_i)W_{ij}$, we have $|d_j/d_i|=1$ whenever $W_{ij}\ne0$, whereas $W_{ij}=0$ forces $W'_{ij}=0$.
Set $D_\varepsilon:=\operatorname{diag}(\operatorname{sgn}d_1,\ldots,\operatorname{sgn}d_n)$. In both cases, $W'_{ij}=(\operatorname{sgn}d_i)(\operatorname{sgn}d_j)W_{ij}$. In matrix form,
\[
 W'=(D_\varepsilon)_{X_0,X_0}WD_\varepsilon.
\]
Multiplying on the left by $S_{X_0}$ gives $S=QTD_\varepsilon$ with $Q:=S_{X_0}(D_\varepsilon)_{X_0,X_0}T_{X_0}^{-1}\in\operatorname{GL}_r(\mathbb Z)$.
\end{proof}

For two full-row-rank \textup{TU} representations of the same labelled matroid, the maximal minors have absolute value $1$ on bases and $0$ on nonbases. In positive rank, projective uniqueness over $\mathbb Q$ and \cref{lem:unit-basis-equivalence} therefore give integral equivalence on the prescribed labels. In rank zero, both matrices have zero rows. We use this fixed-label form of integral uniqueness below.

Lenz \cite[Theorem~1.1 and Lemmas~3.3--3.4]{Lenz} proved representation uniqueness for torsion-free arithmetic matroids with a multiplicative basis; in particular, a basis of multiplicity $1$ meets this hypothesis.
We spell out how the arithmetic-matroid uniqueness results apply here. Let $T=A\otimes B$, where $A$ and $B$ are full-row-rank \textup{TU} matrices with $r_A$ and $r_B$ rows, respectively, and choose bases $I$ and $J$ of their column matroids. The Cartesian basis $I\times J$ has submatrix $A_I\otimes B_J$, whose determinant is
\[
 \det(A_I\otimes B_J)=\det(A_I)^{r_B}\det(B_J)^{r_A}=\pm1.
\]
It follows that $m_T(\varnothing)=m_T(E)=1$; moreover, the columns of $T$ generate the whole ambient integer lattice, so this is an essential representation. Thus the represented arithmetic matroid is torsion-free and surjective. By \cite[Corollary~3.6]{PagariaPaolini}, it satisfies the strong gcd property, which means that its full multiplicity function is determined by its underlying matroid and its basis multiplicities. Pagaria \cite[Theorem~3.10]{PagariaToric} then gives uniqueness of its essential representation on the fixed labels, up to unimodular row operations and column sign changes.
Consequently, if two such tensor products have the same labelled rational matroid and the same corresponding basis multiplicities, their full multiplicity functions agree and Pagaria's theorem gives their integral equivalence. This implication is supplied by existing arithmetic-matroid results, and we do not claim it as new. The new step in our theorem is to derive equality of all corresponding basis multiplicities from the rational matroid isomorphism itself. The Gram determinant argument below establishes this equality and, in fact, proves the required integral equivalence directly.

\begin{proposition}\label{prop:tensor-determinant-minimum}
Let $A\in\mathbb Z^{r_A\times a}$ and $B\in\mathbb Z^{r_B\times b}$ be full-row-rank \textup{TU} matrices with $r_A,r_B>0$, and set $T=A\otimes B$.
Every integer matrix $S$ that is projectively equivalent to $T$ over $\mathbb Q$ satisfies
\[
 \det(SS^{\mathsf t})\ge\det(TT^{\mathsf t}),
\]
with equality if and only if $S=QTD_\varepsilon$ for some $Q\in\operatorname{GL}_{r_Ar_B}(\mathbb Z)$ and some diagonal sign matrix $D_\varepsilon$.
\end{proposition}

\begin{proof}
Retain the basis counts $\alpha,\beta,\alpha_e,\beta_f$ from \cref{lem:tensor-gram-identities}, and write $S=PTD$ with $P\in\operatorname{GL}_{r_Ar_B}(\mathbb Q)$ and $D=\operatorname{diag}(d_{ef}:(e,f)\in[a]\times[b])$, where $d_{ef}\in\mathbb Q^\times$.
Then $\mathcal B(S)=\mathcal B(T)$, and for each $X\in\mathcal B(T)$ we have
\[
 \lambda_X:=\frac{|\det S_X|}{m_T(X)}
 =|\det P|\prod_{(e,f)\in X}|d_{ef}|>0.
\]
For every Cartesian basis $I\times J$ with $I\in\mathcal B(A)$ and $J\in\mathcal B(B)$, total unimodularity gives $m_T(I\times J)=|\det A_I|^{r_B}|\det B_J|^{r_A}=1$, so $\lambda_{I\times J}=|\det S_{I\times J}|\ge1$ since $S$ is an integer matrix.

Assign to each $X\in\mathcal B(T)$ the positive weight $w_X:=m_T(X)^2/\det(TT^{\mathsf t})$.
By \eqref{eq:regular-tensor-square-sum}, we have $\sum_{X\in\mathcal B(T)}w_X=1$.
By \eqref{eq:tensor-basis-incidence}, the total weight of all bases containing $(e,f)$ is $\alpha_e\beta_f/(\alpha\beta)$, which coincides with the fraction of the $\alpha\beta$ Cartesian bases $I\times J$ containing $(e,f)$.
In the geometric mean of the $\lambda_X$, the exponent of $|d_{ef}|$ is precisely this incidence weight. The two means also have the same exponent on $|\det P|$, since both sets of weights sum to $1$. Hence
\[
 \prod_{X\in\mathcal B(T)}\lambda_X^{w_X}
 =\Bigl(\prod_{I\in\mathcal B(A),\,J\in\mathcal B(B)}\lambda_{I\times J}\Bigr)^{1/(\alpha\beta)}.
\]
Applying \eqref{eq:cauchy-binet} and the weighted arithmetic--geometric mean inequality, we obtain
\[
 \frac{\det(SS^{\mathsf t})}{\det(TT^{\mathsf t})}
 =\sum_{X\in\mathcal B(T)}w_X\lambda_X^2
 \ge\Bigl(\prod_{X\in\mathcal B(T)}\lambda_X^{w_X}\Bigr)^2
 =\Bigl(\prod_{I\in\mathcal B(A),\,J\in\mathcal B(B)}\lambda_{I\times J}\Bigr)^{2/(\alpha\beta)}
 \ge1.
\]
If $\det(SS^{\mathsf t})=\det(TT^{\mathsf t})$, equality in the arithmetic--geometric mean inequality forces all $\lambda_X$ for $X\in\mathcal B(T)$ to coincide, and hence to equal $1$.
Since $\det S_X=\det T_X=0$ on nonbases, we obtain $|\det S_X|=|\det T_X|$ for every $X\subseteq[a]\times[b]$ of size $r_Ar_B$. In particular, the corresponding basis multiplicities of $S$ and $T$ agree for every basis of their common rational matroid.
Choosing any Cartesian basis $X_0=I\times J$ provides $|\det T_{X_0}|=1$, and \cref{lem:unit-basis-equivalence} yields $S=QTD_\varepsilon$ with $Q\in\operatorname{GL}_{r_Ar_B}(\mathbb Z)$ and some diagonal sign matrix $D_\varepsilon$.
Conversely, $S=QTD_\varepsilon$ gives $SS^{\mathsf t}=Q(TT^{\mathsf t})Q^{\mathsf t}$ and hence $\det(SS^{\mathsf t})=\det(TT^{\mathsf t})$.
\end{proof}

\subsection{Proof of \texorpdfstring{\cref{thm:integral-rigidity}}{Theorem~\ref*{thm:integral-rigidity}}}

After identifying columns by a rational matroid isomorphism, both Kronecker products minimize the Gram determinant among the integer matrices in the same rational projective equivalence class. Thus the equality case of \cref{prop:tensor-determinant-minimum} applies.

\begin{proposition}\label{prop:matrix-integral-rigidity}
Let $T,S\in\mathbb Z^{r\times n}$, each obtained by permuting the columns of a Kronecker product of two full-row-rank \textup{TU} integer matrices.
If $M_{\mathbb Q}[T]=M_{\mathbb Q}[S]$, then $S=PTD$ for some $P\in\operatorname{GL}_r(\mathbb Z)$ and some diagonal sign matrix $D$.
\end{proposition}

\begin{proof}
If $r=0$, both matrices have zero rows and we may take $P=\mathrm{Id}_0$ and $D=\mathrm{Id}_n$.
Assume $r>0$, and choose a permutation matrix $P_T$ such that $TP_T=A\otimes B$ for full-row-rank \textup{TU} integer matrices $A$ and $B$.
Since $M_{\mathbb Q}[SP_T]=M_{\mathbb Q}[TP_T]$, \cref{prop:tensor-representation-rigidity} implies that $SP_T$ is projectively equivalent over $\mathbb Q$ to $TP_T$, and hence $S$ is projectively equivalent to $T$.
Applying \cref{prop:tensor-determinant-minimum} to the Kronecker product $TP_T$ and the projectively equivalent integer matrix $SP_T$ gives the first inequality below. For the reverse inequality, put $S$ in Kronecker order by a common column permutation of $T$ and $S$ and apply the same proposition with their roles interchanged. Neither permutation changes the Gram determinants. Thus
\[
 \det(SS^{\mathsf t})\ge\det(TT^{\mathsf t})\ge\det(SS^{\mathsf t}).
\]
Hence $\det((SP_T)(SP_T)^{\mathsf t})=\det((TP_T)(TP_T)^{\mathsf t})$, and the equality case of \cref{prop:tensor-determinant-minimum} yields $SP_T=P(TP_T)D'$ for some $P\in\operatorname{GL}_r(\mathbb Z)$ and some diagonal sign matrix $D'$.
Right-multiplying by $P_T^{\mathsf t}$ gives $S=PTD$ with the diagonal sign matrix $D:=P_TD'P_T^{\mathsf t}$.
\end{proof}

\begin{proof}[Proof of \cref{thm:integral-rigidity}]
Set $T=A\otimes B$ and $S=A'\otimes B'$.
Under the column identification given by the prescribed isomorphism, $M_{\mathbb Q}[T]$ and $M_{\mathbb Q}[S]$ coincide and share a common rank $r$.
By \cref{prop:matrix-integral-rigidity}, there exist a unimodular matrix $P\in\operatorname{GL}_r(\mathbb Z)$ and a diagonal sign matrix $D$ with $S=PTD$, proving \textup{(i)}.
The images of $P$ and $D$ in any field $\mathbb F$ are invertible, and the image of $D$ still acts by nonzero column scalings. This proves \textup{(ii)}.
Finally, over $\mathbb Z$, column signs leave the integer span of every subset $X\subseteq E$ unchanged, so
\[
 \langle S_x:x\in X\rangle_{\mathbb Z}
 =P\langle T_x:x\in X\rangle_{\mathbb Z}.
\]
Multiplication by $P$ therefore descends to an isomorphism $\Gamma_T(X)\xrightarrow{\sim}\Gamma_S(X)$ for every $X\subseteq E$.
Since $P$ is independent of $X$, these isomorphisms commute with the natural quotient maps for nested subsets, proving \textup{(iii)}.
\end{proof}

The same rational matroid can arise from two pairs of regular factors with different fibre sizes.

\begin{example}\label{ex:non-cartesian}
For each $a\ge3$, choose a full-row-rank \textup{TU} representation $A_{C_a}$ of the cycle matroid of the $a$-cycle $C_a$, normalized to the identity on a basis.
For $a,b\ge3$, we have $M_{\mathbb Q}[A_{C_a}\otimes A_{C_b}]\cong M^*(K_{a,b})$ by \cite[Proposition~3.5]{FuMaWang}.
Take $M'=M^*(K_{a,b})$ with a full-row-rank \textup{TU} representation $A'$ and $N'=U_{1,1}$ with $B'=[1]$.
Then $M_{\mathbb Q}[A_{C_a}\otimes A_{C_b}]\cong M_{\mathbb Q}[A'\otimes B']$, even though the factor pairs have fibre sizes $(a,b)$ versus $(ab,1)$.
\Cref{thm:integral-rigidity} lifts this isomorphism to an integral equivalence $A_{C_a}\otimes A_{C_b}=PA'D$. Thus its maximal minors are $0$ or $\pm1$. The normalized product contains an identity submatrix. A nonzero square minor cannot already use a unit column for an omitted row, so adjoining these unit columns extends it to a maximal minor of the same absolute value. Hence the normalized product is \textup{TU}.

To obtain an example in which all four factors are simple, connected, and of rank at least $2$, take the \textup{TU} matrices $A_{K_{3,3}}^*:=A_{C_3}\otimes A_{C_3}$ and $A_{K_{3,4}}^*:=A_{C_3}\otimes A_{C_4}$ just described.
Reordering the tensor factors permutes rows and columns. Therefore
\[
 M_{\mathbb Q}[A_{C_3}\otimes A_{K_{3,4}}^*]
 \cong M_{\mathbb Q}[A_{C_3}\otimes A_{C_3}\otimes A_{C_4}]
 \cong M_{\mathbb Q}[A_{C_4}\otimes A_{K_{3,3}}^*].
\]
Here $(M(C_3),M^*(K_{3,4}))$ has fibre sizes $(3,12)$ and ranks $(2,6)$, whereas $(M(C_4),M^*(K_{3,3}))$ has fibre sizes $(4,9)$ and ranks $(3,4)$.
The fibre sizes show that no isomorphism takes fibres to fibres, even after interchanging the factors. Nevertheless, \cref{thm:integral-rigidity} lifts every isomorphism of the two rational products to unimodular row operations and column sign changes.
\end{example}

\section{Smith invariants and exceptional characteristics}\label{sec:integral-data}

Fix a full-row-rank integer matrix $A\in\mathbb Z^{r\times E_0}$ with columns labelled by a finite set $E_0$, and set $M=M_{\mathbb Q}[A]$.
For each $X\subseteq E_0$, let $d_1(X)\mid\cdots\mid d_{r_M(X)}(X)$ be all positive Smith invariant factors of $A_X$, including those equal to $1$, where $r_M(X)=\operatorname{rank}_{\mathbb Q}A_X$.
Taking the quotient in Smith coordinates over $\mathbb Z$ \cite[Theorem~2.1(4)--(5)]{StanleySNF} gives
\[
 \Gamma_A(X)\cong\mathbb Z^{r-r_M(X)}\oplus\bigoplus_{j=1}^{r_M(X)}\mathbb Z/d_j(X)\mathbb Z,
 \qquad
 m_A(X)=\prod_{j=1}^{r_M(X)}d_j(X).
\]
For a finitely generated abelian group $\Gamma$ and a prime $p$, write
\[
 \Gamma[p]:=\{\gamma\in\Gamma:p\gamma=0\}.
\]
This subgroup is an $\mathbb F_p$-vector space.
For each $j$, the subgroup of $\mathbb Z/d_j(X)\mathbb Z$ annihilated by $p$ is trivial if $p\nmid d_j(X)$ and is isomorphic to $\mathbb Z/p\mathbb Z$ if $p\mid d_j(X)$. The free part of $\Gamma_A(X)$ has no nonzero element annihilated by $p$. Hence
\[
 \Gamma_A(X)[p]\cong
 \bigoplus_{\substack{1\le j\le r_M(X)\\ p\mid d_j(X)}}\mathbb Z/p\mathbb Z,
 \qquad
 \dim_{\mathbb F_p}\Gamma_A(X)[p]
 =\#\bigl\{j:1\le j\le r_M(X),\ p\mid d_j(X)\bigr\}.
\]
Because the unimodular left and right multipliers in a Smith decomposition of $A_X$ remain invertible modulo $p$, the rank of $A_X$ over $\mathbb F_p$ is the number of Smith factors $d_j(X)$ not divisible by $p$. Therefore,
\begin{equation}\label{eq:rank-drop-torsion}
 \operatorname{rank}_{\mathbb F_p}A_X
 =r_M(X)-\#\bigl\{j:1\le j\le r_M(X),\ p\mid d_j(X)\bigr\}
 =r_M(X)-\dim_{\mathbb F_p}\Gamma_A(X)[p].
\end{equation}
Since matrix rank is invariant under field extensions, \eqref{eq:rank-drop-torsion} gives the rank of $A_X$ over every field of characteristic $p$, whereas its rank in characteristic $0$ is $r_M(X)$.
Notice also that $\Gamma_A(X)$ and the ambient rank $r$ determine all $r_M(X)$ positive Smith invariant factors of $A_X$.
Indeed, the free rank $r-r_M(X)$ determines $r_M(X)$, the torsion subgroup determines the factors greater than $1$, and the remaining positive factors equal $1$.
Since $|X|$ is also preserved, the matroid isomorphisms in \cref{thm:integral-rigidity} preserve the full Smith normal form of every corresponding column submatrix.

\begin{theorem}\label{thm:regular-characteristic-ranks}
Let $M$ and $N$ be regular matroids with full-row-rank \textup{TU} integer representations $A$ and $B$, respectively, and set $T=A\otimes B$, $E=E(M)\times E(N)$, and $r=r(M)r(N)$.
\begin{enumerate}[label=\textnormal{(\roman*)},leftmargin=2.5em]
\item The matrix $T$ has rank $r$ over every field, and the groups $\Gamma_{M,N}(X)$ for $X\subseteq E$, together with their natural quotient maps, are independent of the chosen \textup{TU} representations up to compatible isomorphism.
\item For every field $\mathbb F$ of characteristic $p>0$ and every $X\subseteq E$,
\[
 \operatorname{rank}_{\mathbb F}T_X
 =\operatorname{rank}_{\mathbb Q}T_X-\dim_{\mathbb F_p}\Gamma_{M,N}(X)[p].
\]
In particular, for every $X\in\mathcal B(M_{\mathbb Q}[T])$, one has $X\in\mathcal B(M_{\mathbb F}[T])$ if and only if $p\nmid m_{M,N}(X)$.
\item The set of exceptional primes is finite and is given by
\[
 \mathcal E(M,N)
 =\bigl\{p\text{ prime}:p\mid m_{M,N}(X)\text{ for some }X\in\mathcal B(M_{\mathbb Q}[T])\bigr\}.
\]
For any field $\mathbb F$, the matroid $M_{\mathbb Q}[T]$ is $\mathbb F$-representable if and only if either $\operatorname{char}\mathbb F=0$, or $\operatorname{char}\mathbb F=p>0$ and $p\notin\mathcal E(M,N)$.
\end{enumerate}
\end{theorem}

\begin{proof}
For any bases $I\in\mathcal B(M)$ and $J\in\mathcal B(N)$, we have
\[
 \det(A_I\otimes B_J)=(\det A_I)^{r(N)}(\det B_J)^{r(M)}=\pm1,
\]
including when $r=0$ by convention.
This unit minor remains nonzero over every field, so $\operatorname{rank}_{\mathbb F}T=r$.
If $A'$ and $B'$ are any other full-row-rank \textup{TU} representations of $M$ and $N$, fixed-label integral uniqueness gives $A'=P^{(A)}AD^{(A)}$ and $B'=P^{(B)}BD^{(B)}$ for unimodular matrices $P^{(A)},P^{(B)}$ and diagonal sign matrices $D^{(A)},D^{(B)}$.
Hence
\[
 A'\otimes B'=(P^{(A)}\otimes P^{(B)})T(D^{(A)}\otimes D^{(B)}).
\]
Multiplication by the unimodular matrix $P^{(A)}\otimes P^{(B)}$ therefore identifies the quotients across all $X\subseteq E$ compatibly with the natural quotient maps, proving \textup{(i)}.

Part \textup{(ii)} follows directly from \eqref{eq:rank-drop-torsion} applied to $T$, invariance of rank under field extensions $\mathbb F_p\subseteq\mathbb F$, and the fact that for $X\in\mathcal B(M_{\mathbb Q}[T])$, the submatrix $T_X$ is $r\times r$ with $|\det T_X|=m_{M,N}(X)$.

For \textup{(iii)}, $M_{\mathbb F_p}[T]$ and $M_{\mathbb Q}[T]$ both have rank $r$ by \textup{(i)}, and every basis of $M_{\mathbb F_p}[T]$ has nonzero determinant over $\mathbb Z$ and hence belongs to $\mathcal B(M_{\mathbb Q}[T])$.
Consequently, $M_{\mathbb F_p}[T]\ne M_{\mathbb Q}[T]$ if and only if some $X\in\mathcal B(M_{\mathbb Q}[T])$ fails to be a basis modulo $p$, which by \textup{(ii)} means $p\mid m_{M,N}(X)$.
Finiteness of $\mathcal B(M_{\mathbb Q}[T])$ and of the prime divisors of each $m_{M,N}(X)\ge1$ implies that $\mathcal E(M,N)$ is finite.
Finally, $T$ represents $M_{\mathbb Q}[T]$ over every field of characteristic $0$ by scalar extension.
When $\operatorname{char}\mathbb F=p>0$, we have $M_{\mathbb F}[T]=M_{\mathbb F_p}[T]$, so \cref{prop:tensor-representation-rigidity} shows that $M_{\mathbb Q}[T]$ is representable over $\mathbb F$ if and only if $p\notin\mathcal E(M,N)$.
\end{proof}

\begin{remark}\label{rem:gram-upper-bound}
When $r(M),r(N)>0$, \cref{lem:tensor-gram-identities} yields an explicit upper bound on $\mathcal E(M,N)$.
Indeed, every Cartesian basis $I\times J$ with $I\in\mathcal B(M)$ and $J\in\mathcal B(N)$ has $m_{M,N}(I\times J)=1$.
Subtracting the $|\mathcal B(M)||\mathcal B(N)|$ Cartesian terms from \eqref{eq:regular-tensor-square-sum} shows that every basis $X\in\mathcal B(M_{\mathbb Q}[A\otimes B])$ with $m_{M,N}(X)>1$ satisfies
\[
 m_{M,N}(X)^2\le |\mathcal B(M)|^{r(N)}|\mathcal B(N)|^{r(M)}-|\mathcal B(M)||\mathcal B(N)|.
\]
Consequently, every $p\in\mathcal E(M,N)$ satisfies $p\le\sqrt{|\mathcal B(M)|^{r(N)}|\mathcal B(N)|^{r(M)}-|\mathcal B(M)||\mathcal B(N)|}$.
\end{remark}

Since a matroid is regular if and only if it is representable over $\mathbb F_2$ and over some field of characteristic different from $2$ \cite[Theorem~6.6.3]{Oxley}, \cref{thm:regular-characteristic-ranks} yields a single-prime test for regularity of the rational tensor product.

\begin{corollary}\label{cor:even-basis-regularity}
For any regular matroids $M$ and $N$ with full-row-rank \textup{TU} representations $A$ and $B$, the following statements are equivalent:
\begin{enumerate}[label=\textnormal{(\roman*)},leftmargin=2.5em]
\item the matroid $M_{\mathbb Q}[A\otimes B]$ is regular;
\item the set $\mathcal E(M,N)$ is empty;
\item the prime $2$ does not belong to $\mathcal E(M,N)$;
\item the multiplicity $m_{M,N}(X)$ is odd for every $X\in\mathcal B(M_{\mathbb Q}[A\otimes B])$.
\end{enumerate}
In particular, $2\in\mathcal E(M,N)$ whenever $\mathcal E(M,N)\ne\varnothing$.
\end{corollary}

\begin{proof}
Implications \textup{(i)}$\Rightarrow$\textup{(ii)}$\Rightarrow$\textup{(iii)} and the equivalence \textup{(iii)}$\Leftrightarrow$\textup{(iv)} follow immediately from \cref{thm:regular-characteristic-ranks}\textup{(ii)}--\textup{(iii)}.
Conversely, if $2\notin\mathcal E(M,N)$, then $M_{\mathbb F_2}[A\otimes B]=M_{\mathbb Q}[A\otimes B]$, which means that $M_{\mathbb Q}[A\otimes B]$ is representable over both $\mathbb F_2$ and $\mathbb Q$.
By \cite[Theorem~6.6.3]{Oxley}, it is regular, proving \textup{(iii)}$\Rightarrow$\textup{(i)}.
\end{proof}

\section{Integral gluing along Seymour decompositions}\label{sec:integral-gluing}

Let $M$ and $N$ be regular matroids.
We now compute the groups $\Gamma_{M,N}(X)$ recursively from a decomposition of $M$.
At a $2$- or $3$-sum, compatible \textup{TU} representations align the shared separator coordinates and present $\Gamma_{M,N}(X)$ as a quotient of $\Gamma_{M_1,N}(X_1)\oplus\Gamma_{M_2,N}(X_2)$.

\subsection{Compatible sum representations}\label{subsec:compatible-sums}

Suppose that $M$ has an Oxley $2$- or $3$-sum decomposition
$M=M_1\oplus_\kappa M_2$, where $M_1$ and $M_2$ are regular matroids
and $\kappa\in\{2,3\}$. Write $E_i=E(M_i)$ and
$\Sigma=E_1\cap E_2$. We call $\Sigma$ the separator. The ground set of $M$ is
$E(M)=(E_1\cup E_2)\setminus\Sigma$.
For a $2$-sum, $|E_i|\ge2$ and $\Sigma=\{e_0\}$, where $e_0$ is neither
a loop nor a coloop in either $M_1$ or $M_2$
\cite[Proposition~7.1.20]{Oxley}. In particular, neither $M_1$ nor
$M_2$ has a cocircuit contained in $\Sigma$, since a singleton
cocircuit is a coloop. For a $3$-sum, $|E_i|\ge7$,
$\Sigma=\{s_1,s_2,s_3\}$ is a triangle in both $M_1$ and $M_2$,
and neither $M_1$ nor $M_2$ has a cocircuit contained in $\Sigma$
\cite[Section~9.3]{Oxley}.

To place the separator in the same coordinates on both sides, choose
full-row-rank \textup{TU} representations $A^{(1)},A^{(2)}$ of $M_1,M_2$.
For a $2$-sum, orient $e_0$ consistently and normalize each matrix on
a basis ending in $e_0$. For a $3$-sum, fix the separator order
$(s_1,s_2,s_3)$, orient the triangle with circuit vector $(1,1,-1)$,
and normalize on bases ending in the ordered pair $(s_1,s_2)$.
These normalizations preserve total unimodularity
\cite[Lemmas~2.2.20 and~2.2.21]{Oxley}.
Place the separator columns last in the chosen order. The two matrices
then have the common block $R_\Sigma$:
\[
 A^{(i)}=\begin{bmatrix}R^{(i)}&0\\ S^{(i)}&R_\Sigma\end{bmatrix},
\]
where $S^{(i)}$ has $\kappa-1$ rows and
\[
 R_\Sigma=
 \begin{cases}
 [1],&\kappa=2,\\[2pt]
 \begin{bmatrix}1&0&1\\0&1&1\end{bmatrix},&\kappa=3.
 \end{cases}
\]
We use the standard $2$-sum construction
\cite[pp.~262--263, discussion around Corollary~7.1.26]{Oxley}
or its $3$-sum counterpart
\cite[proof of Lemma~13.1.7]{Oxley}. In either case, we identify the last
$\kappa-1$ row coordinates of the two matrices and delete the separator
columns, producing the matrix
\begin{equation}\label{eq:compatible-sum-matrix}
 A=\begin{bmatrix}
 R^{(1)}&0\\
 0&R^{(2)}\\
 S^{(1)}&S^{(2)}
 \end{bmatrix},
\end{equation}
which is \textup{TU} and represents $M$.
Since $\Sigma$ contains no cocircuit of $M_i$, it is independent in
$M_i^*$. Hence $E_i\setminus\Sigma$ spans $M_i$
\cite[Proposition~2.1.6(ii)]{Oxley}.
Thus both $A^{(i)}_{E_i\setminus\Sigma}$ have full row rank.
Suppose $(\mathbf u_1,\mathbf u_2,\mathbf v)A=0$,
where $\mathbf v$ corresponds to the last $\kappa-1$ rows.
By reading the two column blocks of \eqref{eq:compatible-sum-matrix}, we have
\[
 (\mathbf u_i,\mathbf v)A^{(i)}_{E_i\setminus\Sigma}=0
 \qquad(i=1,2).
\]
The rows of both restricted matrices are independent, so
$\mathbf u_1$, $\mathbf u_2$ and $\mathbf v$ are zero.
Hence, $A$ has full row rank, and counting its rows gives
$r(M)=r(M_1)+r(M_2)-(\kappa-1)$.
We call $A$ a \emph{compatible sum representation} of $M$.

\subsection{Gluing quotient groups}

Let $B\in\mathbb Z^{r_B\times E(N)}$ be any full-row-rank \textup{TU} representation of $N$, and form the Kronecker products with the compatible matrices:
\[
 T:=A\otimes B,\qquad T^{(i)}:=A^{(i)}\otimes B\quad(i=1,2).
\]
Set $I_\Sigma:=\{e_0\}$ when $\kappa=2$ and $I_\Sigma:=\{s_1,s_2\}$ when $\kappa=3$, and define the shared free abelian \emph{boundary group} of rank $(\kappa-1)r_B$ by
\[
 \Lambda_{\Sigma,B}:=\mathbb Z^{\kappa-1}\otimes\mathbb Z^{r_B}.
\]
Write $r_i=r(M_i)$. The block form \eqref{eq:compatible-sum-matrix} gives the following decompositions of the ambient free abelian groups of $T^{(i)}$ and $T$:
\[
 \Lambda_i=\mathbb Z^{(r_i-(\kappa-1))r_B}\oplus\Lambda_{\Sigma,B},
 \qquad
 \Lambda=\mathbb Z^{(r_1-(\kappa-1))r_B}\oplus\mathbb Z^{(r_2-(\kappa-1))r_B}\oplus\Lambda_{\Sigma,B}.
\]
Let $J\in\mathcal B(N)$, taking $J=\varnothing$ when $r_B=0$.
Since $B_J$ is unimodular and $(R_\Sigma)_{I_\Sigma}=\mathrm{Id}_{\kappa-1}$, the vectors $\mathbf u_{(e,j)}:=\mathbf e_e\otimes B_j$ for $(e,j)\in I_\Sigma\times J$ form a $\mathbb Z$-basis of $\Lambda_{\Sigma,B}$ satisfying $(0,\mathbf u_{(e,j)})=T^{(i)}_{(e,j)}$ in $\Lambda_i$.
In a $3$-sum, $A^{(i)}_{s_3}=A^{(i)}_{s_1}+A^{(i)}_{s_2}$. Thus $\{T^{(i)}_{(e,j)}:(e,j)\in I_\Sigma\times J\}$ generates the subgroup spanned over $\mathbb Z$ by all the separator columns of $T^{(i)}$.

For $X\subseteq E(M)\times E(N)$, set $X_i:=X\cap\bigl((E_i\setminus\Sigma)\times E(N)\bigr)$ for $i=1,2$ and define the boundary homomorphisms
\[
 \eta_i:\Lambda_{\Sigma,B}\longrightarrow\Gamma_{T^{(i)}}(X_i),
 \qquad
 \eta_i(\mathbf y):=[(0,\mathbf y)],
\]
which satisfy $\eta_i(\mathbf u_{(e,j)})=[T^{(i)}_{(e,j)}]$ for all $(e,j)\in I_\Sigma\times J$.

\begin{theorem}\label{thm:integral-gluing}
Let $T,T^{(1)},T^{(2)}$ be the compatible tensor matrices above, and for $X\subseteq E(M)\times E(N)$ let $X_1,X_2$ and $\eta_1,\eta_2$ be as above.
\begin{enumerate}[label=\textnormal{(\roman*)},leftmargin=2.5em]
\item There is a canonical group isomorphism
\[
 \Gamma_T(X)\cong
 \frac{\Gamma_{T^{(1)}}(X_1)\oplus\Gamma_{T^{(2)}}(X_2)}
 {\bigl\langle(\eta_1(\mathbf y),-\eta_2(\mathbf y)):\mathbf y\in\Lambda_{\Sigma,B}\bigr\rangle}.
\]
\item For any two choices of $A^{(1)},A^{(2)},B$ with the same separator order and block $R_\Sigma$, there are isomorphisms $\varphi_i$ between the corresponding summand quotients and one common isomorphism $\psi$ between the boundary groups with $\varphi_i\eta_i=\widetilde\eta_i\psi$ for $i=1,2$. Here $\widetilde\eta_i$ denotes the boundary map for the second choice.
The resulting isomorphisms between the glued quotients preserve labelled column classes up to sign and commute with the natural quotient maps for nested subsets.
\end{enumerate}
\end{theorem}

\begin{proof}
\textup{(i)} Define homomorphisms $\delta:\Lambda_{\Sigma,B}\to\Lambda_1\oplus\Lambda_2$ and $\pi:\Lambda_1\oplus\Lambda_2\to\Lambda$ by
\[
 \delta(\mathbf y):=\bigl((0,\mathbf y),(0,-\mathbf y)\bigr),
 \qquad
 \pi\bigl((\mathbf x_1,\mathbf y_1),(\mathbf x_2,\mathbf y_2)\bigr)
 :=(\mathbf x_1,\mathbf x_2,\mathbf y_1+\mathbf y_2).
\]
Clearly $\pi$ is surjective with $\ker\pi=\operatorname{im}\delta$.
For all surviving columns and all $f\in E(N)$, \eqref{eq:compatible-sum-matrix} gives
\begin{equation}\label{eq:gluing-column-images}
 \pi\bigl(T^{(1)}_{(e,f)},0\bigr)=T_{(e,f)}
 \quad(e\in E_1\setminus\Sigma),
 \qquad
 \pi\bigl(0,T^{(2)}_{(e,f)}\bigr)=T_{(e,f)}
 \quad(e\in E_2\setminus\Sigma).
\end{equation}
Let $W\subseteq\Lambda_1\oplus\Lambda_2$ be the direct sum of the integer spans of the columns of $T^{(1)}$ on $X_1$ and of $T^{(2)}$ on $X_2$.
By \eqref{eq:gluing-column-images}, $\pi(W)=\langle T_x:x\in X\rangle_{\mathbb Z}$, so $\pi$ descends through the quotient projection $q:\Lambda_1\oplus\Lambda_2\to\Gamma_{T^{(1)}}(X_1)\oplus\Gamma_{T^{(2)}}(X_2)$ to a surjective homomorphism
\[
 \overline\pi:\Gamma_{T^{(1)}}(X_1)\oplus\Gamma_{T^{(2)}}(X_2)\longrightarrow\Gamma_T(X)=\Lambda/\pi(W),
 \qquad q(\mathbf z)\longmapsto[\pi(\mathbf z)].
\]
Using $\ker\pi=\operatorname{im}\delta$ and $q(W)=0$, we compute
\begin{equation}\label{eq:gluing-quotient-kernel}
 \ker\overline\pi
 =q\bigl(\pi^{-1}(\pi(W))\bigr)
 =q(\operatorname{im}\delta+W)
 =q(\operatorname{im}\delta)
 =\bigl\langle(\eta_1(\mathbf y),-\eta_2(\mathbf y)):\mathbf y\in\Lambda_{\Sigma,B}\bigr\rangle,
\end{equation}
and the first isomorphism theorem yields \textup{(i)}.

\textup{(ii)} Let $\widetilde A^{(1)},\widetilde A^{(2)}$ be another compatible pair sharing the same separator order and block $R_\Sigma$, and let $\widetilde B$ be another full-row-rank \textup{TU} representation of $N$.
Denote the resulting tensor matrices, boundary group, and boundary maps with tildes.
By fixed-label integral uniqueness,
\[
 \widetilde A^{(i)}=P^{(i)}A^{(i)}D^{(i)}\quad(i=1,2),
 \qquad
 \widetilde B=P^{(B)}BD^{(B)},
\]
for unimodular matrices $P^{(i)},P^{(B)}$ and diagonal sign matrices $D^{(i)},D^{(B)}$.
For $\kappa=3$, invertibility of $P^{(i)}$ ensures that $D^{(i)}_{\Sigma,\Sigma}=\operatorname{diag}(d_1,d_2,d_3)$ preserves $\ker R_\Sigma=\mathbb Q(1,1,-1)^{\mathsf t}$, so $(d_1,d_2,-d_3)^{\mathsf t}\in\mathbb Q(1,1,-1)^{\mathsf t}$, forcing $d_1=d_2=d_3$.
For $\kappa=2$, we simply have $|\Sigma|=1$.
Negating $P^{(i)}$ and $D^{(i)}$ simultaneously if needed, we arrange
\begin{equation}\label{eq:separator-sign-identity}
 D^{(i)}_{\Sigma,\Sigma}=\mathrm{Id}_{|\Sigma|}
 \qquad(i=1,2).
\end{equation}
Then $(P^{(i)}\otimes P^{(B)})T^{(i)}_{(e,f)}=D^{(i)}_{ee}D^{(B)}_{ff}\widetilde T^{(i)}_{(e,f)}$ for all $e\in E_i$ and $f\in E(N)$, so $P^{(i)}\otimes P^{(B)}$ induces an isomorphism
\[
 \varphi_i:\Gamma_{T^{(i)}}(X_i)\longrightarrow\Gamma_{\widetilde T^{(i)}}(X_i),
 \qquad [\mathbf z]\longmapsto\bigl[(P^{(i)}\otimes P^{(B)})\mathbf z\bigr].
\]
Because $A^{(i)}$ and $\widetilde A^{(i)}$ share the separator columns $\begin{bmatrix}0\\ R_\Sigma\end{bmatrix}$ and $(R_\Sigma)_{I_\Sigma}=\mathrm{Id}_{\kappa-1}$, identity \eqref{eq:separator-sign-identity} implies that $P^{(i)}$ fixes every vector $(0,\mathbf w)$ with $\mathbf w\in\mathbb Z^{\kappa-1}$.
Hence both $P^{(1)}\otimes P^{(B)}$ and $P^{(2)}\otimes P^{(B)}$ restrict on $\{0\}\oplus\Lambda_{\Sigma,B}$ to $(0,\mathbf y)\mapsto(0,\psi(\mathbf y))$, where $\psi:=\mathrm{Id}_{\kappa-1}\otimes P^{(B)}:\Lambda_{\Sigma,B}\xrightarrow{\sim}\Lambda_{\Sigma,\widetilde B}$ is an isomorphism satisfying
\[
 \varphi_i\bigl(\eta_i(\mathbf y)\bigr)
 =\bigl[(P^{(i)}\otimes P^{(B)})(0,\mathbf y)\bigr]
 =\bigl[(0,\psi(\mathbf y))\bigr]
 =\widetilde\eta_i\bigl(\psi(\mathbf y)\bigr)
 \qquad(\mathbf y\in\Lambda_{\Sigma,B},\ i=1,2).
\]
Since $\psi$ is surjective, $\varphi_1\oplus\varphi_2$ carries the relation subgroup in \eqref{eq:gluing-quotient-kernel} onto its counterpart for $\widetilde T$, inducing an isomorphism $\Gamma_T(X)\xrightarrow{\sim}\Gamma_{\widetilde T}(X)$.
This isomorphism preserves labelled column classes up to the signs $D^{(i)}_{ee}D^{(B)}_{ff}$ and, being independent of $X$ at the ambient level, commutes with the natural quotient maps for nested subsets.
\end{proof}

As an application of \cref{thm:integral-gluing}\textup{(i)}, we show that every column-span quotient and every exceptional prime of either summand persists in a $1$- or $2$-sum. For convenience, we write $\oplus_1$ for direct sum.

\begin{corollary}\label{cor:gluing-exceptional-monotone}
Let $M_1,M_2,N$ be regular matroids with full-row-rank \textup{TU} representations $A^{(1)},A^{(2)},B$, suppose that $M=M_1\oplus_\kappa M_2$ is defined for some $\kappa\in\{1,2\}$, and let $A$ be a compatible sum representation of $M$.
For each $i\in\{1,2\}$ and every $Y_i\subseteq E(M_i)\times E(N)$, there exists $X\subseteq E(M)\times E(N)$ such that $\Gamma_{M,N}(X)\cong\Gamma_{M_i,N}(Y_i)$, with $X\in\mathcal B(M_{\mathbb Q}[A\otimes B])$ whenever $Y_i\in\mathcal B(M_{\mathbb Q}[A^{(i)}\otimes B])$.
In particular,
\[
 \mathcal E(M_1,N)\cup\mathcal E(M_2,N)\subseteq\mathcal E(M_1\oplus_\kappa M_2,N),
\]
with equality when $\kappa=1$.
\end{corollary}

\begin{proof}
By symmetry, take $i=1$.
For $\kappa=1$, block-diagonalization gives $\Gamma_{M,N}(X_1\sqcup X_2)\cong\Gamma_{M_1,N}(X_1)\oplus\Gamma_{M_2,N}(X_2)$.
Take $X_2$ to be a Cartesian basis of the rational product of $M_2$ and $N$. Its quotient is trivial, so $\Gamma_{M,N}(Y_1\sqcup X_2)\cong\Gamma_{M_1,N}(Y_1)$. Conversely, every basis of the rational product of $M$ and $N$ splits into two bases $X_1,X_2$. Their multiplicities multiply by the direct-sum formula.
By \cref{thm:regular-characteristic-ranks}\textup{(iii)}, this gives $\mathcal E(M_1\oplus_1 M_2,N)=\mathcal E(M_1,N)\cup\mathcal E(M_2,N)$.

Now suppose $\kappa=2$ with separator $\Sigma=\{e_0\}$, and use the compatible matrices $A^{(1)},A^{(2)},A$, where $A^{(2)}_{I_2}=\mathrm{Id}_{r_2}$ for an ordered basis $I_2\in\mathcal B(M_2)$ ending in $e_0$.
We select columns in the second summand to eliminate its nonseparator coordinates and recover the relations imposed by the selected columns over $e_0$.
Because $e_0$ is not a coloop of $M_2$, the bottom row $S^{(2)}$ is nonzero, so there exists $e_2\in E_2\setminus I_2$ with $S^{(2)}_{e_2}=\varepsilon\in\{\pm1\}$.
Fix a basis $J\in\mathcal B(N)$ (taking $J=\varnothing$ if $r_B=0$).
Given $Y_1\subseteq E_1\times E(N)$, write $Y_1=X_1\sqcup(\{e_0\}\times F)$ with $X_1\subseteq(E_1\setminus\{e_0\})\times E(N)$ and $F\subseteq E(N)$, and set
\[
 X_2:=\bigl((I_2\setminus\{e_0\})\times J\bigr)\sqcup(\{e_2\}\times F),
 \qquad
 X:=X_1\sqcup X_2.
\]
Since $A^{(2)}_e=(\mathbf e_e,0)$ for $e\in I_2\setminus\{e_0\}$ and $B_J\in\operatorname{GL}_{r_B}(\mathbb Z)$, the columns of $T^{(2)}$ on $(I_2\setminus\{e_0\})\times J$ span $\mathbb Z^{(r_2-1)r_B}\oplus\{0\}$ inside $\Lambda_2=\mathbb Z^{(r_2-1)r_B}\oplus\Lambda_{\Sigma,B}$.
Modulo that summand, each column $T^{(2)}_{(e_2,f)}=(R^{(2)}_{e_2}\otimes B_f,\varepsilon B_f)$ ($f\in F$) reduces to $(0,\varepsilon B_f)$.
Hence $\eta_2:\Lambda_{\Sigma,B}\to\Gamma_{T^{(2)}}(X_2)$ is surjective with kernel $K_F:=\langle 1\otimes B_f:f\in F\rangle_{\mathbb Z}$.
The gluing relations identify $(0,\eta_2(\mathbf y))$ with $(\eta_1(\mathbf y),0)$.
Since $\eta_2$ is surjective, the first summand maps onto the glued quotient.
A relation $(\eta_1(\mathbf y),-\eta_2(\mathbf y))$ lies in the first summand exactly when $\mathbf y\in K_F$, so the kernel of this map is $\eta_1(K_F)$.
By \cref{thm:integral-gluing}\textup{(i)},
\[
 \Gamma_T(X)
 \cong\Gamma_{T^{(1)}}(X_1)/\eta_1(K_F)
 \cong\Gamma_{T^{(1)}}(Y_1).
\]
Finally, $|X|=|Y_1|+(r_2-1)r_B$; when $Y_1$ is a rational basis of $T^{(1)}$, we have $|X|=r(M)r_B$ and $|\Gamma_T(X)|=m_{M_1,N}(Y_1)<\infty$, so $X$ is a rational basis of $T$ with $m_{M,N}(X)=m_{M_1,N}(Y_1)$.
Applying \cref{thm:regular-characteristic-ranks}\textup{(iii)} yields $\mathcal E(M_1,N)\subseteq\mathcal E(M_1\oplus_2 M_2,N)$.
\end{proof}

\subsection{Seymour recursion}

Recall that a matroid is \emph{graphic} if it is the cycle matroid of a graph, and \emph{cographic} if its dual is graphic.
Write $R_{10}$ for the rank-$5$ regular matroid represented over $\mathbb F_2$ by all ten weight-$3$ vectors in $\mathbb F_2^5$ \cite[Section~13.1 and Appendix]{Oxley}.
By Seymour's decomposition theorem \cite{Seymour}, see also \cite[Theorem~13.1.1]{Oxley}, every regular matroid admits a \emph{Seymour decomposition tree} whose leaves are graphic, cographic, or isomorphic to $R_{10}$, and whose internal nodes are $1$-, $2$-, or $3$-sums.

\begin{corollary}\label{cor:seymour-recursion}
Let $M$ and $N$ be regular matroids, and fix a Seymour decomposition tree of $M$ with full-row-rank \textup{TU} representations of its leaves and of $N$.
For each $X\subseteq E(M)\times E(N)$, the quotient $\Gamma_{M,N}(X)$, together with the classes of its labelled tensor columns, can be computed recursively: using direct sums at $1$-sums and \cref{thm:integral-gluing} at $2$- and $3$-sums.
\end{corollary}

\begin{proof}
Let $B$ be the fixed full-row-rank \textup{TU} representation of $N$, and choose a basis $J\in\mathcal B(N)$, taking $J=\varnothing$ if $r(N)=0$.
Assign pairwise disjoint auxiliary label sets, all disjoint from $E(M)$, to the separators at internal $2$- and $3$-sum nodes.
Make all basis and sign choices along the tree independently of $X\subseteq E(M)\times E(N)$.

For each node $v$ with matroid $M_v$ on $E_v=E(M_v)$, set $X_v:=X\cap(E_v\times E(N))$.
Working bottom-up from the leaves to the root, we construct a full-row-rank \textup{TU} representation $A_v$ of $M_v$ and retain the quotient and all labelled column classes
\[
 \Gamma_v:=\Gamma_{A_v\otimes B}(X_v),\qquad
 c_v(e,f):=[(A_v)_e\otimes B_f]\in\Gamma_v
 \quad\bigl((e,f)\in E_v\times E(N)\bigr),
\]
starting from the given leaf representations at the leaves.

Let $v$ be an internal node with children $v_1$ and $v_2$.
If $M_v=M_{v_1}\oplus_1 M_{v_2}$, set $A_v:=\operatorname{diag}(A_{v_1},A_{v_2})$.
Since $X_v=X_{v_1}\sqcup X_{v_2}$, the block-diagonal matrix $A_v\otimes B=\operatorname{diag}(A_{v_1}\otimes B,A_{v_2}\otimes B)$ identifies $\Gamma_v$ with $\Gamma_{v_1}\oplus\Gamma_{v_2}$, sending $c_v(e,f)$ to $(c_{v_1}(e,f),0)$ for $e\in E_{v_1}$ and to $(0,c_{v_2}(e,f))$ for $e\in E_{v_2}$.

Suppose instead that $M_v=M_{v_1}\oplus_\kappa M_{v_2}$ with $\kappa\in\{2,3\}$ and separator $\Sigma_v=E_{v_1}\cap E_{v_2}$.
Since $\Sigma_v\cap E(M)=\varnothing$, we have $X_{v_i}=X_v\cap\bigl((E_{v_i}\setminus\Sigma_v)\times E(N)\bigr)$ for $i=1,2$.
Choose the representations of the two children in compatible form, with the fixed separator order and common block $R_{\Sigma_v}$, and use these representations in the recursive construction.
This choice is possible by fixed-label integral uniqueness; the induced unimodular coordinate changes transport the child quotients and labelled column classes, up to the corresponding column signs.
Moreover, \cref{thm:integral-gluing}\textup{(ii)} ensures that different compatible choices give isomorphic quotient data, compatibly with the natural quotient maps.
Form $A_v$ from $A_{v_1}$ and $A_{v_2}$ via \eqref{eq:compatible-sum-matrix}; by the compatible-sum argument above, $A_v$ is a full-row-rank \textup{TU} representation of $M_v$.
Applying \cref{thm:integral-gluing}\textup{(i)} to the compatible tensor matrices $A_{v_1}\otimes B$, $A_{v_2}\otimes B$, and their compatible sum $A_v\otimes B$, we obtain a surjective homomorphism
\[
 \overline\pi_v:\Gamma_{v_1}\oplus\Gamma_{v_2}\longrightarrow\Gamma_v
\]
with kernel
\[
 \bigl\langle(\eta_{v,1}(\mathbf y),-\eta_{v,2}(\mathbf y)):
 \mathbf y\in\Lambda_{\Sigma_v,B}\bigr\rangle,
\]
where the boundary maps satisfy
\[
 \eta_{v,i}(\mathbf u_{(e,j)})=c_{v_i}(e,j)
 \qquad\bigl((e,j)\in I_{\Sigma_v}\times J\bigr).
\]
Finally, \eqref{eq:gluing-column-images} gives the surviving column classes:
\[
 c_v(e,f)=\overline\pi_v(c_{v_1}(e,f),0)
 \quad(e\in E_{v_1}\setminus\Sigma_v),
 \qquad
 c_v(e,f)=\overline\pi_v(0,c_{v_2}(e,f))
 \quad(e\in E_{v_2}\setminus\Sigma_v).
\]
At the root $\rho$, we have $M_\rho=M$ and $X_\rho=X$.
Fixed-label integral uniqueness compares the root representations arising from two sets of auxiliary choices. The resulting unimodular coordinate change induces the isomorphisms of quotients. These preserve the labelled column classes up to sign and commute with the quotient maps as $X$ varies.
\end{proof}

\section{Tensor products of graphic matroids}\label{sec:graphic-examples}

We realize cyclic groups as basis quotients in tensor squares of complete-graph cycle matroids by selecting rectangle columns in spanning-tree coordinates. We then interpret the quotients for graphic factors using square boundaries in a complete bipartite graph.

\subsection{Cyclic quotients of complete-graph tensor squares}\label{subsec:cyclic-quotients}

Hanusa and Zaslavsky \cite[Theorem~2]{HanusaZaslavsky} computed the least common multiple of the nonzero square minors of the Kronecker product of a complete-graph incidence matrix with a two-column integer matrix.
Babson and Billera's Example~5.3 \cite[Section~5]{BabsonBillera} already gives a family with an arbitrary positive integer parameter. 

Fix $n\ge3$, give $K_n$ the vertex set $\{0,\ldots,n-1\}$, and orient each edge $\{i,j\}$ from $i$ to $j$ for $0\le i<j\le n-1$.
Form the incidence matrix whose $\{i,j\}$-column is $-\mathbf e_i+\mathbf e_j$, and delete row $0$ to obtain the $(n-1)\times\binom{n}{2}$ reduced incidence matrix $C$.
Order its rows as $1,\ldots,n-1$ and its columns lexicographically by $(i,j)$.
For the path spanning tree $\tau$ with edges $\tau_j=\{j-1,j\}$ for $1\le j\le n-1$, the submatrix $C_\tau=[C_{\tau_1}\ \cdots\ C_{\tau_{n-1}}]$ is unit upper triangular.
Define
\[
 A_{K_n}:=C_\tau^{-1}C,
\]
retaining the row and column labels of $C$, so that $(A_{K_n})_{\tau_j}=\mathbf e_j$ for $j\in[n-1]$.
Since $C$ is a full-row-rank \textup{TU} representation of $\mathcal K_n$ \cite[Lemmas~5.1.3 and~5.1.4]{Oxley} and $\tau\in\mathcal B(\mathcal K_n)$, the matrix $A_{K_n}$ is also a full-row-rank \textup{TU} representation of $\mathcal K_n$ \cite[Lemmas~2.2.20 and~2.2.21]{Oxley}.
We set
\[
 T_{K_n}:=A_{K_n}\otimes A_{K_n},
\]
with rows labelled by $(k,\ell)\in[n-1]^2$ and columns by $(e,f)\in E(K_n)\times E(K_n)$ in the induced lexicographic orders.

\begin{proposition}\label{prop:complete-graph-multiplicities}
For all integers $d\ge1$ and $n\ge d+2$, there exists a basis $X_{n,d}$ of $M_{\mathbb Q}[T_{K_n}]$ such that
\[
 m_{\mathcal K_n,\mathcal K_n}(X_{n,d})=d,
 \qquad
 \Gamma_{\mathcal K_n,\mathcal K_n}(X_{n,d})\cong\mathbb Z/d\mathbb Z.
\]
\end{proposition}

\begin{proof}
Because $C_{\{i,j\}}=\sum_{s=i+1}^j C_{\tau_s}$ for $0\le i<j\le n-1$, column $\{i,j\}$ of $A_{K_n}$ is the indicator vector of the discrete interval $\{i+1,\ldots,j\}\subseteq[n-1]$, and every nonempty interval $\{a,\ldots,b\}\subseteq[n-1]$ arises from the edge $\{a-1,b\}\in E(K_n)$.
Consequently, the columns of $T_{K_n}$ are precisely the indicator vectors of discrete rectangles in $[n-1]^2$.

To obtain an identity block, we place the selected points other than $(1,1)$ so that each can be isolated from the others by a rectangle with lower corner $(1,1)$.
Since $n-1\ge d+1$, we may select the $d+1$ distinct row labels $(1,1)$ and $(i+1,d+2-i)$ for $i=1,\ldots,d$, in that order.
The rectangle $\{2,\ldots,d+1\}^2$ contains $(i+1,d+2-i)$ for every $1\le i\le d$ and misses $(1,1)$.
By contrast, for each $1\le i\le d$, the rectangle $[i+1]\times[d+2-i]$ contains $(1,1)$ and $(i+1,d+2-i)$ while missing $(s+1,d+2-s)$ for all $s\ne i$.
Order the $d+1$ columns with $\{2,\ldots,d+1\}^2$ first, followed by $[i+1]\times[d+2-i]$ for $i=1,\ldots,d$. On the chosen rows they give the square submatrix
\[
 W_d=\begin{bmatrix}
  0&\mathbf 1_d^{\mathsf t}\\
  \mathbf 1_d&\mathrm{Id}_d
 \end{bmatrix},
 \qquad \mathbf 1_d=(1,\ldots,1)^{\mathsf t}\in\mathbb Z^d.
\]
Write $\mathbf c_j$ and $\mathbf r_i$ for the columns and rows of $W_d$. One column operation and one row operation diagonalize $W_d$ over $\mathbb Z$:
\begin{equation}\label{eq:cyclic-block-reduction}
 W_d
 \xrightarrow{\;\mathbf c_1\leftarrow\mathbf c_1-\sum_{j=2}^{d+1}\mathbf c_j\;}
 \begin{bmatrix}-d&\mathbf 1_d^{\mathsf t}\\ 0&\mathrm{Id}_d\end{bmatrix}
 \xrightarrow{\;\mathbf r_1\leftarrow\sum_{i=2}^{d+1}\mathbf r_i-\mathbf r_1\;}
 \operatorname{diag}(d,\mathrm{Id}_d).
\end{equation}
For each unselected row $(k,\ell)\in[n-1]^2$, adjoin the unit-rectangle column $(\tau_k,\tau_\ell)$, which vanishes on all $d+1$ selected rows and is therefore distinct from the $d+1$ columns already chosen.

Let $X_{n,d}$ be the resulting set of $(n-1)^2$ columns.
Placing the $d+1$ selected rows and columns first and ordering the remaining columns to match their rows puts $(T_{K_n})_{X_{n,d}}$ into block lower-triangular form $\bigl[\begin{smallmatrix}W_d&0\\ L&\mathrm{Id}\end{smallmatrix}\bigr]$.
Clearing $L$ by unimodular column operations and applying \eqref{eq:cyclic-block-reduction} yields $\operatorname{diag}(d,\mathrm{Id}_{(n-1)^2-1})$.
Since $|\det\bigl((T_{K_n})_{X_{n,d}}\bigr)|=d\ge1$, we have $X_{n,d}\in\mathcal B(M_{\mathbb Q}[T_{K_n}])$, with $\Gamma_{\mathcal K_n,\mathcal K_n}(X_{n,d})\cong\mathbb Z/d\mathbb Z$ and $m_{\mathcal K_n,\mathcal K_n}(X_{n,d})=d$.
By \cref{thm:regular-characteristic-ranks}\textup{(i)}, the same holds for any full-row-rank \textup{TU} representation of $\mathcal K_n$.
\end{proof}

\begin{proof}[Proof of \cref{thm:intro-realizations}]
Take $n=d+2$ in \cref{prop:complete-graph-multiplicities}.
By \cref{thm:regular-characteristic-ranks}\textup{(ii)}--\textup{(iii)}, the cyclic quotient $\mathbb Z/d\mathbb Z$ implies that $X_{d+2,d}$ drops in rank by $1$ modulo every prime dividing $d$ and remains a basis modulo all other primes.
Taking $d=p$ gives $p\in\mathcal E(\mathcal K_{p+2},\mathcal K_{p+2})$.
\end{proof}

In particular, \cref{prop:complete-graph-multiplicities} gives $\{p\text{ prime}:p\le n-2\}\subseteq\mathcal E(\mathcal K_n,\mathcal K_n)$. Substituting Cayley's formula $|\mathcal B(\mathcal K_n)|=n^{n-2}$ into the bound in \cref{rem:gram-upper-bound} gives an explicit upper bound for every prime in $\mathcal E(\mathcal K_n,\mathcal K_n)$.
These bounds do not determine the exact set $\mathcal E(\mathcal K_n,\mathcal K_n)$ for general $n$.

\subsection{Cellular model}

Martin and Reiner \cite{MartinReiner} gave a cographic realization over $\mathbb Q$ for two cycles of distinct prime lengths. Hidaka and Itoh \cite[Section~5.2]{HidakaItoh} recorded the rational cographic realization for arbitrary cycle lengths and used a double-star spanning tree to prove total unimodularity for basis-normalized circuit products. Fu, Ma, and Wang \cite[Proposition~3.5]{FuMaWang} gave a cographic realization over every field for a cycle paired with a $2$-connected outerplanar simple graph. In the two-cycle case, pairs of factor edges label edges of a complete bipartite graph.

The model here uses pairs of factor edges to label squares. For complete-graph factors, Babson and Billera \cite[Section~5]{BabsonBillera} used the same square boundaries to study first homology. We use integral coordinates in the group of $1$-cycles to identify the quotients and their maps for arbitrary connected simple graph factors.
Let $G$ and $H$ be finite connected simple graphs on disjoint vertex sets $U$ and $V$.
Let $K_{U,V}$ be the complete bipartite graph with parts $U$ and $V$, directing each edge $[u,v]$ from $u\in U$ to $v\in V$.
Fix arbitrary edge orientations of $G$ and $H$, with $+1$ at each head and $-1$ at each tail, and choose one root vertex in each graph.
Deleting the root rows from the signed vertex--edge incidence matrices gives full-row-rank \textup{TU} representations $A_G$ of $M(G)$ and $A_H$ of $M(H)$ \cite[Lemmas~5.1.3 and~5.1.4]{Oxley}.
For directed edges $e:u_0\to u_1$ in $G$ and $f:v_0\to v_1$ in $H$, define the cellular $1$-cycle
\[
 z_{(e,f)}:=[u_1,v_1]-[u_0,v_1]-[u_1,v_0]+[u_0,v_0],
\]
which traces the oriented four-cycle $u_0v_0u_1v_1u_0$ in $K_{U,V}$.
For each $X\subseteq E(G)\times E(H)$, form $\mathscr S_X=\mathscr S_X(G,H)$ from $K_{U,V}$ by attaching one square with boundary $z_{(e,f)}$ for each $(e,f)\in X$.

\begin{theorem}\label{thm:graphic-homology}
Let $G$ and $H$ be finite connected simple graphs on disjoint vertex sets $U$ and $V$, and let $A_G,A_H$ and $z_{(e,f)}$ be as above.
\begin{enumerate}[label=\textnormal{(\roman*)},leftmargin=2.5em]
\item There is a basis of the group of integral $1$-cycles of $K_{U,V}$ in which the boundary chains $z_{(e,f)}$ have coordinate matrix $A_G\otimes A_H$.
Over every field $\mathbb F$, the boundaries on $X\subseteq E(G)\times E(H)$ therefore represent $M_{\mathbb F}[A_G\otimes A_H]|_X$.
\item For every $X\subseteq E(G)\times E(H)$, this basis induces an isomorphism
\[
 \Gamma_{A_G\otimes A_H}(X)\cong H_1(\mathscr S_X(G,H);\mathbb Z)
\]
sending the class of each tensor column $(e,f)$ to the homology class of $z_{(e,f)}$. For $X\subseteq Y$, these isomorphisms are compatible with the natural quotient map and the homomorphism induced by the inclusion $\mathscr S_X\hookrightarrow\mathscr S_Y$.
\item If $X\in\mathcal B(M_{\mathbb Q}[A_G\otimes A_H])$, then
\[
 |H_1(\mathscr S_X;\mathbb Z)|=m_{M(G),M(H)}(X),
 \qquad
 H_2(\mathscr S_X;\mathbb Z)=H_2(\mathscr S_X;\mathbb Q)=0.
\]
\end{enumerate}
\end{theorem}

\begin{proof}
Identify $1$-chains of $K_{U,V}$ with arrays $(c_{u,v})_{(u,v)\in U\times V}$, where $c_{u,v}$ is the coefficient of $[u,v]$.
Since $\partial_1([u,v])=\mathbf e_v-\mathbf e_u$ and $U\cap V=\varnothing$, the $1$-cycles are precisely the arrays whose row and column sums all vanish.
Deleting the root row $u_*\in U$ and root column $v_*\in V$ projects the $1$-cycle group isomorphically onto the free module labelled by $(U\setminus\{u_*\})\times(V\setminus\{v_*\})$, both over $\mathbb Z$ and over every field $\mathbb F$.
Indeed, any assignment of retained entries uniquely determines the remaining ones via
\[
 c_{u,v_*}=-\sum_{v\ne v_*}c_{u,v}\quad(u\ne u_*),
 \qquad
 c_{u_*,v}=-\sum_{u\ne u_*}c_{u,v}\quad(v\ne v_*),
 \qquad
 c_{u_*,v_*}=\sum_{u\ne u_*,\,v\ne v_*}c_{u,v}.
\]

In array form, $z_{(e,f)}=(\mathbf e_{u_1}-\mathbf e_{u_0})\otimes(\mathbf e_{v_1}-\mathbf e_{v_0})$, so deleting the root entries in each factor yields the coordinate vector $(A_G)_e\otimes(A_H)_f$.
Hence the coordinate matrix of $(z_{(e,f)})_{(e,f)\in X}$ is $(A_G\otimes A_H)_X$, proving \textup{(i)}.
By cellular homology \cite[Theorem~2.35]{Hatcher}, $H_1(\mathscr S_X;\mathbb Z)$ is the group of integral $1$-cycles of $K_{U,V}$ modulo the subgroup generated by $\{z_{(e,f)}:(e,f)\in X\}$.
Under the same basis identification, this quotient is $\Gamma_{A_G\otimes A_H}(X)$, and independence of the cycle coordinates from $X$ gives compatibility with inclusions $\mathscr S_X\hookrightarrow\mathscr S_Y$, proving \textup{(ii)}.

Finally, since $A_G$ and $A_H$ are full-row-rank \textup{TU} representations of $M(G)$ and $M(H)$, the Kronecker product $A_G\otimes A_H$ has full row rank by \cref{thm:regular-characteristic-ranks}\textup{(i)}.
When $X\in\mathcal B(M_{\mathbb Q}[A_G\otimes A_H])$, the matrix $(A_G\otimes A_H)_X$ is square and nonsingular over $\mathbb Q$, so $|H_1(\mathscr S_X;\mathbb Z)|=|\det\bigl((A_G\otimes A_H)_X\bigr)|=m_{M(G),M(H)}(X)$ by \textup{(ii)}.
Moreover, since $\mathscr S_X$ has no $3$-cells and the cellular boundary map $\partial_2$ is injective over $\mathbb Z$ and $\mathbb Q$, we have $H_2(\mathscr S_X;\mathbb Z)=H_2(\mathscr S_X;\mathbb Q)=0$.
\end{proof}

Assume $|U|,|V|\ge2$ for the interpretation in terms of spanning $2$-trees. The full square complex $\mathscr S_{E(G)\times E(H)}(G,H)$ satisfies $H_1(\mathscr S_{E(G)\times E(H)};\mathbb Z)=0$ because $A_G\otimes A_H$ contains a unimodular Cartesian basis.
By \cref{thm:graphic-homology}, both $H_1(\mathscr S_X;\mathbb Q)$ and $H_2(\mathscr S_X;\mathbb Q)$ vanish when $X$ is a rational basis. Conversely, the vanishing of $H_1$ makes the boundary map from rational $2$-chains to rational $1$-cycles surjective. The vanishing of $H_2$ makes it injective because there are no $3$-cells. Therefore $X$ is a rational basis of $M_{\mathbb Q}[A_G\otimes A_H]$.
Each such $\mathscr S_X$ contains the connected $1$-skeleton $K_{U,V}$ (so $\widetilde H_0(\mathscr S_X;\mathbb Q)=0$) and has $|X|=(|U|-1)(|V|-1)=\dim_{\mathbb Q}H_1(K_{U,V};\mathbb Q)$ square $2$-cells.
In the sense of Duval, Klivans, and Martin \cite[Definition~2.2 and Proposition~2.3]{DuvalKlivansMartin}, these are precisely the cellular spanning $2$-trees of $\mathscr S_{E(G)\times E(H)}(G,H)$.
By \cref{lem:tensor-gram-identities}, the sum of $|H_1(\mathscr S_X;\mathbb Z)|^2$ over these spanning $2$-trees is $|\mathcal B(M(G))|^{|V|-1}|\mathcal B(M(H))|^{|U|-1}$.
For the spanning tree of $K_{U,V}$ consisting of all edges incident with at least one of the two roots, the reduced up--down Laplacian is the Gram matrix of $A_G\otimes A_H$.
Its determinant is the same sum by the cellular matrix-tree theorem \cite[Theorem~2.8(2)]{DuvalKlivansMartin}.
Combining \cref{prop:complete-graph-multiplicities} with \cref{thm:graphic-homology} realizes every finite cyclic group as the torsion group of such a cellular spanning $2$-tree in \cref{cor:cellular-all-cyclic}.

\begin{corollary}\label{cor:cellular-all-cyclic}
For every integer $d\ge1$ and any two vertex-disjoint labelled copies $G,H$ of $K_{d+2}$, there exists $X\subseteq E(G)\times E(H)$ whose square complex $\mathscr S_X=\mathscr S_X(G,H)$ satisfies
\[
 H_1(\mathscr S_X;\mathbb Z)\cong\mathbb Z/d\mathbb Z,
 \qquad
 H_1(\mathscr S_X;\mathbb Q)=H_2(\mathscr S_X;\mathbb Q)=0.
\]
\end{corollary}

\begin{proof}
Take $X=X_{d+2,d}$ from \cref{prop:complete-graph-multiplicities} under the edge labels of $G$ and $H$.
By \cref{thm:graphic-homology}\textup{(ii)}--\textup{(iii)}, $H_1(\mathscr S_X;\mathbb Z)\cong\Gamma_{M(G),M(H)}(X)\cong\mathbb Z/d\mathbb Z$, whence $H_1(\mathscr S_X;\mathbb Q)=0$, and $H_2(\mathscr S_X;\mathbb Q)=0$.
\end{proof}

\section*{Acknowledgements}

This work is supported by the National Natural Science Foundation of China under Grant No.~12571350 and by the Guangdong Basic and Applied Basic Research Foundation under Grant Nos.~2026A1515012237 and 2025A1515010457.

\section*{Conflicts of Interest}

The authors declare that they have no conflicts of interest.

\section*{AI Declaration}

The authors developed the original results and main methods.
ChatGPT and OpenAI's Codex assisted with proofs, computational checks,
literature searches, and English-language editing. The authors verified
the arguments and results and take full responsibility for the manuscript.

\bigskip
\noindent\textbf{Houshan Fu}\\*
School of Mathematics and Information Science, Guangzhou University\\*
Guangzhou 510006, Guangdong, P. R. China\\*
Email: \href{mailto:fuhoushan@gzhu.edu.cn}{fuhoushan@gzhu.edu.cn}

\medskip
\noindent\textbf{Yujiao Ma}\\*
School of Mathematics, Hunan University\\*
Changsha 410082, Hunan, P. R. China\\*
Email: \href{mailto:yujiaoma@hnu.edu.cn}{yujiaoma@hnu.edu.cn}

\medskip
\noindent\textbf{Suijie Wang} (corresponding author)\\*
School of Mathematics, Hunan University\\*
Changsha 410082, Hunan, P. R. China\\*
Email: \href{mailto:wangsuijie@hnu.edu.cn}{wangsuijie@hnu.edu.cn}

\end{document}